\documentclass[11pt,reqno]{amsproc}

\usepackage{mathtools}
\usepackage{amssymb}
\usepackage{amsthm}
\usepackage{esint}
\usepackage{mathrsfs}
\usepackage{amssymb} 
\usepackage{mathrsfs} 

\usepackage[abbrev,lite,nobysame]{amsrefs}

\usepackage[margin=1in]{geometry}
\usepackage{graphicx}
\usepackage[dvipsnames]{xcolor}
\usepackage{enumitem}
\usepackage{comment}

\usepackage{tikz}
\usetikzlibrary{calc,intersections}

\usepackage[
  colorlinks=true,
  pdfstartview={FitV\space null},
  linkcolor=BrickRed,
  citecolor=black,
  urlcolor=black
]{hyperref}

\renewcommand{\eprint}[1]{%
  \href{https://arxiv.org/abs/#1}{\nolinkurl{#1}}}

\hypersetup{
  pdftitle={On the optimal uniqueness of signed solutions for the continuity equation with Sobolev velocity fields}, 
  pdfauthor={Roberto Colombo; Massimo Sorella} 
}

\newtheorem{proposition}{Proposition}[section]
\newtheorem{lemma}[proposition]{Lemma}
\newtheorem{corollary}[proposition]{Corollary}
\newtheorem{theorem}[proposition]{Theorem}

\theoremstyle{definition}
\newtheorem{definition}[proposition]{Definition}

\newtheorem{remark}[proposition]{Remark}

\numberwithin{equation}{section}

\DeclareMathOperator{\supp}{supp}

\newcommand{\sign}{\operatorname{sign}}
\newcommand{\dist}{\operatorname{dist}}
\newcommand{\fr}{\penalty-20\null\hfill$\blacksquare$}
\newcommand{\res}{\mathop{\hbox{\vrule height 7pt width .5pt depth 0pt
			\vrule height .5pt width 6pt depth 0pt}}\nolimits}

            \newcommand{\graph}{\rm graph}

\makeatletter

\renewcommand{\subsubsection}{%
  \@startsection{subsubsection}{3}%
    {\normalparindent}%
    {.5\linespacing\@plus.7\linespacing}%
    {-.5em}%
    {\normalfont\bfseries}%
}

\def\@tocline#1#2#3#4#5#6#7{%
  \relax
  \ifnum #1>\c@tocdepth
  \else
    \par
    \addpenalty\@secpenalty
    \addvspace{#2}%
    \begingroup
      \hyphenpenalty\@M
      \@ifempty{#4}{%
        \@tempdima\csname r@tocindent\number#1\endcsname\relax
      }{%
        \@tempdima#4\relax
      }%
      \parindent\z@
      \leftskip#3\relax
      \advance\leftskip\@tempdima\relax
      \rightskip\@pnumwidth plus4em
      \parfillskip-\@pnumwidth
      #5\leavevmode
      \hskip-\@tempdima
      \ifcase #1
        \or
        \or \hskip1em
        \or \hskip2em
        \else \hskip3em
      \fi
      #6\nobreak\relax
      \dotfill
      \hbox to\@pnumwidth{\@tocpagenum{#7}}%
      \par\nobreak
    \endgroup
  \fi
}

\makeatother

\newcommand{\eps}{\varepsilon}

\newcommand{\dd}{\mathop{}\!\mathrm{d}}

\newcommand{\R}{\mathbb{R}}
\newcommand{\N}{\mathbb{N}}

\newcommand{\T}{\mathbb{T}}

\usepackage{bbm}
\newcommand{\diver}{\operatorname{div}}

\usepackage{graphicx}
\usepackage{tikz}
\usetikzlibrary{arrows.meta,positioning}

\definecolor{MatchingInk}{HTML}{161A1F}
\definecolor{MatchingGuide}{HTML}{8A96A5}
\definecolor{MatchingBlue}{HTML}{1665AB}
\definecolor{MatchingRed}{HTML}{B51F29}
\definecolor{MatchingGreen}{HTML}{18813A}

\tikzset{
  matching slices/.style={
    x=1cm, y=1cm, line cap=round, line join=round,
    every node/.style={font=\small, text=MatchingInk, inner sep=1pt},
  },
  matching axis/.style={
    draw=MatchingInk, line width=.75pt,
    -{Stealth[length=6pt,width=5pt]},
  },
  matching dimension/.style={
    draw=MatchingInk, line width=.75pt,
    {Stealth[length=6pt,width=5pt]}-{Stealth[length=6pt,width=5pt]},
  },
  matching guide/.style={
    draw=MatchingGuide, line width=.55pt,
    dash pattern=on 1.6pt off 2.3pt,
  },
  matching curve/.style={draw=MatchingBlue, line width=1.7pt},
  matching context/.style={draw=MatchingBlue, line width=1.1pt},
  matching branch/.style={draw=MatchingInk, line width=1.2pt},
  matching dashed/.style={dash pattern=on 4pt off 3pt},
  matching alpha edge/.style={draw=MatchingRed, line width=1.7pt},
  matching beta edge/.style={draw=MatchingGreen, line width=1.7pt},
  matching point/.style={
    circle, fill=MatchingInk, draw=white, line width=.5pt,
    minimum size=5.2pt, inner sep=0pt, outer sep=0pt,
  },
  matching axis label/.style={font=\Large},
  matching curve label/.style={font=\Large, text=MatchingBlue},
}

\usetikzlibrary{arrows.meta,positioning,decorations.markings,decorations.pathreplacing}

\tikzset{
  trajectory arrow/.style={
    postaction={decorate},
    decoration={markings,mark=at position #1 with
      {\arrow{Stealth[length=6pt,width=5pt]}}},
  },
}

\begin{document}

\title[Uniqueness of signed solutions]{\vspace*{-3cm} On the optimal uniqueness of signed solutions\\ for the continuity equation with Sobolev velocity fields}

\author[Roberto Colombo and Massimo Sorella]{Roberto Colombo and Massimo Sorella}

\email{massimo.sorella@unibas.ch}
\email{roberto.colombo@epfl.ch}



\begin{abstract}
We study the continuity equation for a Sobolev velocity field with bounded divergence and establish an optimal uniqueness result in terms of the integrability of the solutions and the Sobolev regularity of the velocity field. This improves the well-known threshold established in the seminal work of DiPerna and Lions \cite{DL89}.
Our proof takes a Lagrangian point of view. 
We use a Smirnov-type decomposition in terms of forward-backward trajectories:
to deduce uniqueness for the continuity equation, it suffices to establish a triviality statement for each curve in this decomposition. 
We do this by combining an asymmetric Lusin--Lipschitz inequality with estimates on the evolution of the optimal matching cost among points where a forward–backward trajectory intersects each time slice.
\end{abstract}

\maketitle

 \tableofcontents

\section{Introduction}
In this manuscript we study the well-posedness of weak solutions to the continuity equation. 
Let $d\ge 2$ be the dimension, $\T^{d}$ be the $d$-dimensional torus, $b:[0,1]\times\T^d\to\R^d$ be a Borel velocity field and
$\rho_0\in\mathcal{M}(\T^d)$ an initial measure. Throughout,
we consider weak solutions of the continuity equation, understood as
weak-$*$ continuous curves
$[0,1]\ni t\mapsto\rho_t\in\mathcal{M}(\T^d)$
with initial value $\rho_0$, such that $b\in L^1(|\rho|)$ and
\begin{equation}\label{eq:continuity}
    \partial_t\rho+\diver(b\rho)=0
    \qquad\text{in }(0,1)\times\T^d
\end{equation}
holds in the sense of distributions.
For Lipschitz velocity fields, existence and uniqueness of weak solutions to \eqref{eq:continuity} follow from the classical Cauchy--Lipschitz theory.

In this work we focus on the case of velocity fields with Sobolev spatial regularity. More precisely, we consider a velocity field $b \in L^1([0,1]; W^{1,p}(\T^{d};\R^{d}))$ with bounded divergence $\diver b \in L^{\infty}([0,1]\times \T^{d})$, and study the well-posedness to the continuity equation for weak solutions $\rho \in L^\infty([0,1]; L^q(\T^d))$, where $p,q \in [1,\infty]$ are given integrability exponents. In this setting, DiPerna and Lions proved in \cite{DL89} the existence and uniqueness of weak solutions to the continuity equation within the range
\begin{align} \label{eq:DiPerna-Lions}
    \frac{1}{p} + \frac{1}{q}\leq 1 \tag{DL}\,.
\end{align}
The unique solution is Lagrangian in the sense that $\rho(t, \cdot) \mathscr L^d = X (t,0, \cdot)_\# (\rho_{0} \mathscr L^d)$, where $X: [0,1]\times [0,1]\times \T^d \to \T^d$ is the regular Lagrangian flow introduced by DiPerna and Lions in \cite{DL89} and Ambrosio in \cite{A04}. For a Sobolev velocity field $b \in L^1 ([0,1]; W^{1,1}(\T^{d};\R^{d}))$ with bounded divergence, this is the unique map, up to negligible modifications, satisfying the following properties \cites{A08,AC14}: 
\begin{itemize}

\smallskip
\item [$(i)$] for every $s,r, t \in [0,1]$,
\begin{equation*}
    X(t, s, X(s, r, x))= X(t, r, x)\qquad \text{for a.e.~$x\in \T^{d}$}\,;
\end{equation*}

\smallskip
\item [$(ii)$] for every $s\in [0,1]$ and a.e.~$x\in \T^{d}$, the curve $t\mapsto X(t, s, x)$ is absolutely continuous and solves
      $$
        \partial_t X(t,s, x)=b(t,X(t,s, x))\quad \text{for a.e.~$t\in (0,1)$}\,,\qquad X(s, s, x)=x\,;
$$

\smallskip
\item [$(iii)$] there is a constant $C_{X} \in (0,\infty)$ such that for every $s,t \in [0,1]$ and every Borel set
      $A\subseteq\T^d$,
      \begin{equation}\label{eq:bounded-compression}
          \mathscr{L}^d \left(\{x\in\T^d:X(t,s,x)\in A\}\right)
        \le C_{X} \mathscr{L}^d(A)\,.
      \end{equation}
\end{itemize}
The result of DiPerna and Lions was further extended by Ambrosio \cite{A04} to the case of $BV$ velocity fields and bounded densities. 

Later, Bruè, Colombo, and De Lellis \cite{BCDL21}
improved the uniqueness threshold \eqref{eq:DiPerna-Lions} of DiPerna and Lions
for \emph{non-negative} weak solutions with integrability exponents
$p,q\in[1,\infty]$ satisfying
\begin{align} \label{eq:optimal-threshold}
    \frac{1}{p} + \frac{1}{q} < 1 + \frac{1}{dq} \tag{OPT}\,.
\end{align}
The proof of this result exploits the Lagrangian representation of non-negative solutions given by Ambrosio's superposition principle, which does not hold in general for signed solutions; see the discussion below for more details. 

In the opposite direction, several non-uniqueness results for the continuity equation in the setting considered here have been obtained over the past decade. The convex integration technique, introduced for the continuity equation by Modena and Székelyhidi in \cite{MS18} and subsequently refined in \cites{MS20,BCDL21}, established non-uniqueness in the range $\frac{1}{p}+\frac{1}{q}>1+\frac{1}{d}$. Note that the threshold equality case in this relation for the exponents corresponds to the critical scaling of the Sobolev embedding $W^{1,p}\hookrightarrow L^{q'}$.
Related constructions also obtained non-uniqueness of trajectories starting from almost every initial point \cite{PS23}. This range has later been improved in a non-quantitative way in \cite{CCK26}. Furthermore, Cheskidov and Luo \cite{CL24} obtained non-uniqueness beyond this range by allowing weaker integrability in time for the solutions. 

More recently, Bruè, Colombo, and Kumar introduced a new self-similar technique in \cite{BCK24} inspired by \cite{K24} and established the optimal non-uniqueness result in a range of integrability exponents that matches exactly the complement of \eqref{eq:optimal-threshold}, except possibly for the endpoint equality: for any $p,q\in[1,\infty)$ satisfying
$$
\frac{1}{p}+\frac{1}{q}>1 + \frac{1}{d q}\,,
$$
they construct a velocity field $b\in C([0,1];W^{1,p}(\T^{d};\R^{d}))$ that is intermittent in both space and time, together with two distinct non-negative weak solutions having the same initial datum.

The remaining gap in this theory concerns the uniqueness of \emph{signed} weak solutions in the range
\begin{align} \label{eq:open}
    1<\frac{1}{p}+\frac{1}{q}\leq 1+\frac{1}{dq}\,.
\end{align}
The main result of this manuscript fills this gap, including the upper endpoint. More precisely, we prove the following.

\begin{theorem} \label{thm:continuity-uniqueness}
    Let $d\ge2$, $p\in [1,\infty]$, $q\in[1,\infty]$ be such that
    \begin{equation}\label{eq:range}
    \frac{1}{p} + \frac{1}{ q} \le  1+ \frac{1}{dq}\,,\qquad (p,q)\neq (d,1)\,.
    \end{equation}
Let $b \in L^1\left([0,1];W^{1,p}(\T^{d};\R^{d})\right)$
 be a velocity field such that $\diver b \in L^\infty ([0,1]\times \T^{d})$. Then, for every $\rho_{0} \in L^{q}(\T^{d})$, the continuity equation \eqref{eq:continuity} admits a unique weak solution 
$
 \rho\in L^\infty\left([0,1];L^q(\mathbb T^d)\right)
$
 with $\rho(0,\cdot)=\rho_{0}$.
This weak solution is Lagrangian, i.e.
\begin{equation*}
    \rho(t,\cdot)\mathscr{L}^{d}= X(t,0,\cdot)_{\#}(\rho_{0}\mathscr{L}^{d})\qquad \forall\, t\in[0,1]\,,
\end{equation*}
where $X$ denotes the unique regular Lagrangian flow of $b$.
\end{theorem}
\begin{remark}
The critical case $(p,q)=(d,1)$ requires a separate argument. Uniqueness holds under the assumption that the spatial gradient of the velocity field belongs to the Lorentz space $L^{d,1}$, as shown in Theorem~\ref{thm:uniqueness-Lorentz} in Section~\ref{sec:critical}.
For any Lorentz index $s>1$, however, one can adapt the method of \cite{BCK24} to construct an incompressible velocity field $b$ with $\nabla b\in L^\infty_t L^{d,s}_x$ for which the continuity equation admits two distinct weak solutions in $L^\infty_t L^1_x$ with the same initial datum in $L^{1}$. Theorem~\ref{thm:continuity-uniqueness} is thus sharp in the sense that uniqueness may fail outside the range~\eqref{eq:range}.\fr
\end{remark}

As a direct consequence of this theorem we deduce a new result for the incompressible two-dimensional Euler equations. We recall that $\omega: [0,1]\times \T^2 \to \R$ is a weak solution of the two-dimensional Euler equations in vorticity form if it is a distributional solution of
\begin{align} \label{eq:EU} \tag{EU}
    \begin{cases}
        \partial_t \omega + \diver (u \omega) = 0\,,
        \\
        u = D^\perp (-\Delta)^{-1} \omega\,,
        \\
        \omega (0, \cdot) = \omega_{0} (\cdot)\,.
    \end{cases}
\end{align}
  Here $D^\perp=(\partial_{2},-\partial_{1})$ denotes the rotated gradient and $\omega=\partial_1 u_2-\partial_2 u_1$. We say that $\omega \in L^{\infty}([0,1]; L^p (\T^2))$ for $p\geq 1$ is a renormalised solution if for any $\beta \in C^1 (\R)\cap L^\infty (\R)$ we have that $\beta (\omega)$ is a weak solution to the continuity equation with initial datum $\beta (\omega_{0})$. In particular, this implies $\| \omega (t)\|_{L^p} = \| \omega_{0}\|_{L^p}$ for any $t \in [0,1]$. From the result of DiPerna and Lions \cite{DL89} it is straightforward to show that if $\omega \in L^{\infty}([0,1]; L^p (\T^2))$ is a weak solution of \eqref{eq:EU} and $p\geq 2$, then $\omega$ is a renormalised solution; see \cite{FML06}. Several results establish renormalisation under extra conditions, for instance for vanishing viscosity solutions; see \cites{CS15,CCS20,CNSS17,CCS21}. The following corollary addresses the question of renormalisation of weak solutions to two-dimensional Euler equations in vorticity form for $p\in [3/2,2)$ without extra assumptions, as posed in  \cite{BCK26}*{Problem 1.5}. 
\begin{corollary}\label{cor:rinormalization-eulero}
    If $\omega \in L^\infty ([0,1]; L^p (\T^2))$ is a weak solution to the two-dimensional Euler equations in vorticity form \eqref{eq:EU} with $p\geq  3/2$, then $\omega$ is a renormalised solution.
\end{corollary}

Indeed, from Calder\'on--Zygmund estimates we obtain that $u\in L^\infty_t W^{1,p}_x$, and we can then apply Theorem \ref{thm:continuity-uniqueness} with $d=2$ and $p= q\ge 3/2$.

\subsection*{Historical development and strategy of the proof}

Theorem \ref{thm:continuity-uniqueness} is obtained by combining several ideas and techniques introduced over the past decades. As a starting point, we recall the strategy adopted in \cite{BCDL21} to prove uniqueness for non-negative weak solutions to the continuity equation within the optimal range \eqref{eq:optimal-threshold}. A crucial ingredient is Ambrosio's superposition principle; see \cites{AGS05,A08}. Given a Borel velocity field $b:[0,1]\times\T^d\to\R^d$, let $\Gamma_b$ denote the set of pairs $(\gamma,x)\in AC([0,1];\T^d)\times\T^d$ for which $\gamma$ is a forward trajectory starting at $x$, that is,
\begin{equation*}
    \gamma(0)=x\,,\qquad \gamma'(t)=b(t,\gamma(t))\quad\text{for a.e.~}t\in(0,1)\,.
\end{equation*}
For each $t\in[0,1]$, let $e_t:C([0,1];\T^d)\times\T^d\to\T^d$ denote evaluation at time $t$, so that $e_t(\gamma,x)=\gamma(t)$.
\begin{definition} \label{d:superposition}
    A curve in the space of measures $\rho\in C_{w^{*}}([0,1];\mathcal{M}(\T^{d}))$ is transported by a superposition measure if there exists a finite signed measure $\eta\in\mathcal{M}(C([0,1];\T^d)\times\T^d)$ concentrated on $\Gamma_b$ such that $(e_t)_\#\eta=\rho_{t}$ for every $t\in [0,1]$.
\end{definition}
Ambrosio's superposition principle states that for a Borel velocity field $b$, if $\rho$ is a non-negative weak solution with $b \in  L^1 (|\rho|)$, then $\rho$ is transported by a non-negative superposition measure.
We now describe how this Lagrangian decomposition can be used to prove uniqueness of non-negative solutions of the continuity equation with Sobolev velocity fields. 

We first consider a Sobolev velocity field $b \in L^1 ([0,1]; W^{1,p}(\T^{d};\R^{d}))$ with $p>d$, using its continuous spatial representative for a.e.~$t\in(0,1)$. In this regime, Caravenna and Crippa \cite{CC21} proved uniqueness of forward trajectories for almost every starting point, and deduced uniqueness of non-negative integrable solutions of the continuity equations. Their argument is reminiscent of the quantitative Lagrangian approach developed by Crippa and De Lellis
in \cite{CDL08}; see also \cite{BB20}  for a Lagrangian approach to uniqueness. We consider a forward trajectory $(\gamma,x)\in \Gamma_b$ and the regular Lagrangian flow trajectory $Y(t) = X(t,0,x)$ of the velocity field $b$. By Morrey's inequality (see the first point in Lemma \ref{lemma:morrey}), for a.e.~$t\in(0,1)$,
\begin{align*}
    \frac{\dd}{\dd t}\lvert Y(t)-\gamma(t)\rvert
    &\le \lvert b(t,Y(t))-b(t,\gamma(t))\rvert \\
    &\le C_{d,p}\left(\fint_{B_{\lvert Y(t)-\gamma(t)\rvert}(Y(t))}
            \lvert Db(t,z)\rvert^p \dd z\right)^{1/p}
            \lvert Y(t)-\gamma(t)\rvert \\
    &\le C_{d,p}\,G(t,Y(t))\,\lvert Y(t)-\gamma(t)\rvert\,,
\end{align*}
where $G$ is the Hardy--Littlewood maximal function $
G(t,x):=\bigl[M(|Db(t,\cdot)|^p)(x)\bigr]^{1/p}$. Denoting by $C_{X}$ a compression constant for the regular Lagrangian flow as in \eqref{eq:bounded-compression}, standard bounds on the maximal function give
\begin{align} \label{eq:bounded-compression-maximal}
    \int_{\mathbb T^d}\int_0^1G(t,X(t,0,x)) \dd t \dd x
\le C_{X}\int_0^1\|G(t,\cdot)\|_{L^1} \dd t
\le C_{X} C_{d,p}\int_0^1\|Db (t,\cdot)\|_{L^p} \dd t<\infty\,.
\end{align}
Thus, $t\mapsto G(t, X(t, 0, x))$ is integrable for a.e.~$x\in \T^{d}$, and Gr\"onwall inequality implies the uniqueness of forward trajectories for a.e.~starting point; see \cite{CC21}*{Corollary 5.2}. This, coupled with the superposition principle, gives uniqueness of non-negative solutions to the continuity equation with an $L^{1}$ initial datum in the case $p>d$.

For the case $1<p\leq d$, we fix some $ r\in [p,p\tfrac{d-1}{d-p})$\footnote{For $p=d$, fix any finite $r\geq d$.}.  By the asymmetric Lusin--Lipschitz inequality \cite{BCDL21}*{Corollary 9.1}, one can choose a representative of $b$ and functions $f_t\in L^1(\T^d)$ and $g_t\in L^r(\T^d)$ satisfying
\begin{equation}
    \| f_t\|_{L^1} \leq C_{d,p,r}\|Db (t, \cdot)\|_{L^p}\,,
    \qquad
    \| g_t\|_{L^r} \leq C_{d,p,r}\|Db (t, \cdot)\|_{L^p}\,,
\end{equation}
together with
$$
    |b(t,x)-b(t,y)|
    \leq |x-y|\bigl(f_t(x)+g_t(y)\bigr)
    \qquad \forall\, x, y \in \T^{d}\,.
$$
We now consider $(\gamma,x)\in \Gamma_b$ and $(X(\cdot, 0, x),x) \in \Gamma_b$, where $X$ is the regular Lagrangian flow of $b$. Then, for a.e.~$t \in (0,1)$,
\begin{align} \label{eq:gronwall-forward}
    \frac{d}{dt}\lvert X(t,0, x)-\gamma(t)\rvert
    &\leq \lvert b(t,X(t,0,x))-b(t,\gamma(t))\rvert \\
    &\leq \lvert X(t,0,x)-\gamma(t)\rvert
    \bigl(f_t(X(t,0,x))+g_t(\gamma(t))\bigr)\,. \notag
\end{align}
Let $\eta$ be a superposition measure associated to the non-negative solution $\rho \in L^\infty ([0,1]; L^q (\T^d))$, as given by Ambrosio's superposition principle. Using the bounded compression property of the regular Lagrangian flow as in \eqref{eq:bounded-compression} and \eqref{eq:optimal-threshold}, we deduce that
$\int_0^1 \bigl(f_t(X(t,0,x))+g_t(\gamma(t)) \bigr) \dd t< \infty$ for $\eta$-a.e.~$(\gamma, x)$. Gr\"onwall's inequality then gives $\gamma (t)= X(t,0,x)$ for $\eta$-a.e.~$(\gamma, x)$. This implies that $\rho$ coincides with the solution transported by the regular Lagrangian flow, concluding the proof of uniqueness for non-negative solutions. 

The argument outlined above uses the non-negativity of the solution only to apply the superposition principle. In particular, Theorem \ref{thm:continuity-uniqueness} would follow directly if the superposition principle held for signed weak solutions of the continuity equation with Sobolev velocity fields. We prove in Section \ref{sec:counterexample} that this is not the case in general. We use the velocity field constructed in \cite{BCK24} as a building block and develop a general rescaling argument that forces every superposition measure to have infinite total variation.
\begin{theorem}\label{thm:main-superposition}
    Let $d\geq 2$ and $p\in [1,d)$. There exists a divergence-free velocity field $b \in C\left([0,1]; W^{1,p}(\T^{d};\R^{d})\right) \cap C^0 ([0,1]\times \T^d; \R^{d})$ for which there is a weak solution $\rho \in L^{\infty}([0,1];L^{1}(\T^{d}))$ of the continuity equation 
    that is not transported by any superposition measure as in Definition \ref{d:superposition}.
\end{theorem}

A first observation on the necessity of the non-negativity assumption of solutions for the superposition principle was given by Gusev in \cite{G18}. The example is particularly simple and instructive: consider the one-dimensional vector field $f(x)= \mathbbm{1}_{P} (x) - \mathbbm{1}_{P^c}(x)$ where $P \subset \R$ is a Borel set such that $|P \cap I| >0$ and $|P^c \cap I|>0$ for any open interval $I \subset \R$. This one-dimensional bounded vector field does not admit any forward trajectory and at the same time it admits the stationary non-trivial weak solution $\rho_t = f(x) \dd x$. 
Afterwards, based on this one-dimensional vector field $f$, in \cite{BG19} Bonicatto and Gusev proposed a time-dependent velocity field defined as $b(t,x) = f(x) \mathbbm{1}_{\graph(F)} (t,x)$, where $\graph(F)$ is the graph of the primitive $F:[0,1]\to \R$ of $f$. This velocity field has unique forward trajectories, which are in fact constant in time, whereas the continuity equation admits a nontrivial signed measure-valued solution with zero initial datum. In particular, these solutions are not transported by a superposition measure as in Definition \ref{d:superposition}.

However, a general signed solution of the continuity equation admits the Smirnov-type decomposition used by Ambrosio and Bernard in \cite{AB08}, involving curves that may move both forward and backward in time. Following \cite{CC21}, we call a space-time valued absolutely continuous curve \(\gamma=(\tau,z)\in AC([0,1];[0,1]\times\T^d)\) a forward-backward trajectory of \(b\) if
\begin{equation}\label{eq:FB-ODE}
     z'(s) = \tau'(s) b(\tau(s),z(s)) \qquad\text{for a.e.~}s\in(0,1)\,.
\end{equation}
The trajectory follows $b$ forward in time on $\{ \tau'>0\}$ and backward in time on $\{ \tau'<0\}$. We say that such curve is trivial if it coincides with the reparametrization of a single forward trajectory:
\begin{definition} \label{d:triviality}
Let $\gamma=(\tau,z): [0,1]\to\mathbb{R}\times\mathbb{T}^d$ be a forward-backward trajectory of $b$. We say that $\gamma$ is \emph{trivial} if there exist an interval $I\subseteq\mathbb{R}$ containing $\tau([0,1])$ and a locally absolutely continuous curve $Y:I\to\mathbb{T}^d$ such that $Y'(t)=b(t,Y(t))$ for a.e.~$t \in I$ and
$$
    z(s)=Y(\tau(s))\qquad \forall\, s\in [0,1]\,.
$$
\end{definition}

Caravenna and Crippa observe in \cite{CC21} that if every forward-backward trajectory starting at $(t_0,x_0)$ is trivial for a.e.~$(t_0,x_0)\in(0,1)\times\T^d$, then the continuity equation admits a unique integrable solution with prescribed initial datum; see also Lemma \ref{lemma:main} below for a precise statement. In particular, they asked whether, for a velocity field $b\in L^\infty([0,1];W^{1,p}(\T^{d};\R^{d}))$ with $p>d$ and bounded divergence, forward-backward trajectories are necessarily trivial for almost every starting point $(t_0,x_0)$. The following result answers this question and covers Theorem \ref{thm:continuity-uniqueness} in the case $p>d$.

\begin{theorem} \label{thm:ae-triviality-p>d}
    Let $d\ge 2$, $p>d$. Let $b\in L^{\infty}([0,1]; W^{1,p}(\T^{d};\R^{d}))$ be a velocity field such that $\diver b\in L^{\infty}([0,1]\times \T^{d})$, and let $X$ be the regular Lagrangian flow of $b$. We use a Borel representative of $b$ such that $b(t,\cdot)$ is continuous for a.e.~$t\in(0,1)$. Then, for a.e.~$\xi \in (0,1)\times \T^{d}$, the following holds: if $\gamma=(\tau,z):[0,1]\to [0,1]\times \T^{d}$ is an absolutely continuous curve that solves \eqref{eq:FB-ODE} with $\gamma(0)=\xi$, then
    \begin{equation*}
        z(s) = X(\tau(s), \tau(0), z(0))\qquad \forall\, s\in [0,1]\,.
    \end{equation*}
\end{theorem}

The same result holds under Lorentz $L^{d,1}$ spatial integrability for the gradient of the velocity field; see Theorem \ref{thm:ae-triviality-Lorentz} in  Section \ref{sec:critical}.

We now explain the idea of the proof of this result.
The natural first attempt is to try to apply a Gr\"onwall-type argument using Morrey's inequality from the first point of Lemma \ref{lemma:morrey}.
We set $Y(t)=X(t,\tau(0),z(0))$ and we define
$D(s)=|z(s)-Y(\tau(s))|$. We compute, for a.e.~$s\in(0,1)$,
\begin{align} \label{eq:gronwall-heuristics}
    \frac{d}{ds}D(s)
    &\leq | \tau'(s)|
    \bigl|
        b(\tau(s),z(s))-b(\tau(s),Y(\tau(s)))
    \bigr|
    \\
    &\leq C_{d,p}| \tau'(s)|
        \left(
            \fint_{B_{D(s)}(Y(\tau(s)))}
            |D_xb(\tau(s),x)|^p \dd x
        \right)^{1/p} D(s)\,. \notag
\end{align}
To close the Gr\"onwall argument we need 
$$
\int_0^1 | \tau'(s)|
    \left(
        \fint_{B_{D(s)}(Y(\tau(s)))}
        |D_xb(\tau(s),x)|^p \dd x
    \right)^{1/p}
\dd s < \infty \,.
$$
Using the one-dimensional area formula and $r(t)= \max_{s\in \tau^{-1}(t)} D(s)$ we obtain
\begin{equation} \label{eq:not-integrable}
\begin{split}
&\int_0^1 |\dot\tau(s)|
\left(
    \fint_{B_{D(s)}(Y(\tau(s)))}
    |D_xb(\tau(s),x)|^p \dd x 
\right)^{1/p} \dd s \\
&\qquad\qquad\leq 
\int_\R \# \tau^{-1}(t)
\left(
    \fint_{B_{r(t)}(Y(t))}
    |D_xb(t,x)|^p \dd x 
\right)^{1/p} \dd t\,.
\end{split}
\end{equation} 
All that we infer from $\dot\tau\in L^1$ using the area formula is that the multiplicity $\# \tau^{-1}(\cdot)$ is in $L^{1}$. Thus, the integral on the right-hand side is in general unbounded.

We will therefore consider a different strategy.
The crucial step is to derive estimates for the separation of forward-backward trajectories in the physical variable $t= \tau (s)$ rather than in the auxiliary time variable $s$.
However, the function $\tau$ is not monotone in general and therefore $\tau^{-1}(t)$ may contain multiple
elements. For a.e.~$t\in(0,1)$, we write 
$$\tau^{-1}(t)=\{s_1,\dots,s_{2N-1}\}\,,$$ where for the time being we assume that the multiplicity is odd for convenience.
We are interested in quantifying locally the separation of the points $\{ Y(t), z(s_1),\dots,z(s_{2N-1})\}$ on a forward-backward trajectory $\gamma= (\tau, z)$.
More precisely, we let $r = r(t) \geq 0$ be the smallest radius for which
$$
\{z(s_1),\dots,z(s_{2N-1})\} \subset \overline{B_r(Y(t))}\,.
$$
In the Gr\"onwall-type argument in the auxiliary variable $s$ \eqref{eq:gronwall-heuristics} we are comparing all the points of a  forward-backward trajectory with the regular Lagrangian flow $Y(\tau(s))$ and we have the inequality
\begin{align} \label{eq:standard}
    \sum_{j=1}^{2N-1}
    |b(t,z(s_j))-b(t,Y(t))|
    \leq C_{d,p} r N
        \left(\fint_{B_r(Y(t))} |D_xb(t,x)|^p \dd x \right)^{1/p} \,.
\end{align}
The main gain in our approach is given by the observation that we do not need to  compare all the points of the forward-backward trajectory with the regular Lagrangian flow, but we can consider an optimal matching pairing of the points $\{Y(t), z(s_1),\dots, z(s_{2N-1})\}$; see \eqref{eq:distance}.
More precisely, for any finite set with even cardinality
$A= \{a_1,\dots,a_{2N}\}\subset \T^d$, 
the optimal matching cost of the set $A$ is given by 
$$
\mathcal W(A):=\min_{\sigma\in\mathcal S_{2N}}
    \sum_{j=1}^{N}|a_{\sigma(2j-1)}-a_{\sigma(2j)}|\,,
$$
where $\mathcal S_{2N}$ denotes the set of permutations of
$\{1,\dots,2N\}$.

Now, choosing $A_{t}:=\{Y(t),z(s_1),\dots,z(s_{2N-1})\}=\{a_{1},\dots,a_{2N}\}$, we wish to control the evolution of $t\mapsto \mathcal{W}(A_{t})$. For a.e.~$t\in (0,1)$, in Lemma \ref{lem:technical-derivative-matching} we get
\begin{align} \label{eq:bound-cost}
    \left | \frac{d}{dt} \mathcal{W} (A_t) \right |\le \sum_{j=1}^{N}
        |b(t,a_{\sigma(2j-1)})
        -b(t,a_{\sigma(2j)})|\,,
\end{align}
where $\sigma\in \mathcal{S}_{2N}$ is a permutation that realizes the minimum in the definition of $\mathcal{W}(A_{t})$. 
On the other hand, thanks to the optimality of $\sigma$, 
with the packing argument presented in Lemma~\ref{lemma:packing} we are able to improve the exponent
of $N$ in estimate \eqref{eq:standard} getting
\begin{equation} \label{eq:packing-heuristics}
     \sum_{j=1}^{N}
        |b(t,a_{\sigma(2j-1)})
        -b(t,a_{\sigma(2j)})| \leq C_{d,p}r N^{1-\frac1p}
        \left(
            \fint_{B_{3r}(Y(t))}
            |D_xb(t,x)|^p \dd x
        \right)^{1/p}
    \,.
\end{equation}
For almost every initial point, the right-hand side is now integrable in $\dd t$  by H\"older inequality.
In this way,  for $p>d$ we prove $\mathcal{W} (A_t)\equiv 0$\footnote{Informally, one might expect to apply Grönwall's inequality combining \eqref{eq:bound-cost} and \eqref{eq:packing-heuristics} with $r$ replaced by $\mathcal{W}(A_t)$. However, the argument is more delicate since $\mathcal{W} (A_t)$ may be smaller than $r$ in general.} for a.e.~$(t_0,x_0)$, implying the almost everywhere triviality of forward-backward trajectories. In the case $p>d$,  Theorem \ref{thm:continuity-uniqueness} also follows from the general uniqueness criterion for the continuity equation based on a.e.~triviality of forward-backward trajectories; see Lemma \ref{lemma:main}.

The strategy for proving the general result for $p,q$ satisfying \eqref{eq:optimal-threshold} requires an asymmetric Lusin--Lipschitz estimate (see the second point of Lemma \ref{lemma:morrey}) but is otherwise similar. 
To this end, we first construct a superposition measure $\eta$ associated with $|\rho|$ and concentrated on forward-backward trajectories by treating time as an additional spatial variable, following the approach of Ambrosio and Bernard \cite{AB08} inspired by Smirnov's decomposition of currents \cite{S94}; see Lemma~\ref{lem:superposition-signed}. We then prove that $\eta$-almost every forward-backward trajectory is trivial.

\subsection*{Notation} Throughout the paper, we use the following notation.
We let $\N$ be the set of positive integers, and we set $\N_0:=\N\cup\{0\}$. In $\R$, we define the sign function as $\sign(x):=\frac{x}{|x|}$ if $x\neq 0$ and $\sign(0):=0$. For functions $f$ defined in space-time we often use the notation $f_{t}(x)$ for $f(t,x)$. For an absolutely continuous measure $\rho\ll \mathscr{L}^{d}$, we use $\rho$ also to denote its density with respect to the Lebesgue measure.

\section{Preliminaries}\label{sec:preliminaries}
In this section we record the two main ingredients used in the proofs of our theorems: the Smirnov-type decomposition of general signed solutions to the continuity equations in terms of forward-backward curves, and the Lusin--Lipschitz estimates for Sobolev vector fields.

\subsection{The Smirnov decomposition}
Smirnov \cite{S94} established a general decomposition of $1$-currents into simple curves which was used by Ambrosio and Bernard \cite{AB08} to prove uniqueness of signed measure solutions to the continuity equation for velocity fields that satisfy an Osgood condition. Here we obtain a simplified version of this decomposition for signed solutions with zero endpoint data, which suffices for our purposes, by applying the classical Ambrosio superposition principle with time as an additional space variable. For convenience, we take the time component of the forward-backward trajectories $\gamma=(\tau, z)$ in this decomposition to have unit speed, so that $|\tau'|=1$ almost everywhere.

\begin{definition} \label{d:forward-backward}
    Let $b: [0,1]\times \T^d \to \R^d$ be a Borel velocity field. We define
\begin{equation*}
\Sigma_b:=
\left\{
\begin{gathered}
(\gamma,\xi)=\bigl((\tau,z),(t_{0},x_{0})\bigr)
  \in AC\bigl([0,1]; [0,1]\times\T^d\bigr)
  \times\bigl([0,1]\times\T^d\bigr)\,: \\[2mm]
 z'(s)= \tau'(s)\,b\bigl(\tau(s),z(s)\bigr)
  \quad\text{for a.e.~}s\in(0,1)\,, \\[1mm]
 \tau'(s)\in\{\pm1\}
  \quad\text{for a.e.~}s\in(0,1)\,, \\[1mm]
\tau(0)=t_{0}\,,\quad z(0)=x_{0}
\end{gathered}
\right\}\,.
\end{equation*}
\end{definition}

\smallskip
\begin{lemma} \label{lem:superposition-signed}
    Let $b:[0,1]\times\T^d\to\R^d$ be a Borel velocity field. Let $\rho \in C_{w^*}([0,1]; \mathcal{M}(\T^{d}))$ with $b\in L^1(|\rho|)$ be a weak solution to the continuity equation with velocity $b$ and such that $\rho_0\equiv\rho_1\equiv0$. Let $\sigma:[0,1]\times \T^{d}\to \{-1, 0, 1\}$ be a Borel function such that $\rho= \sigma |\rho|$.
    Then, there exists a non-negative measure
    $$\eta \in \mathcal{M}_{+}\left(C([0,1];[0,1]\times \T^{d})\times ([0,1]\times \T^{d})\right)$$
    with the following properties:
    \begin{itemize}

    \smallskip
        \item [(i)] $\eta$ is concentrated on $\Sigma_{b}$. Moreover, for $\eta$-a.e.~$(\gamma, \xi)\in \Sigma_{b}$ with $\gamma=(\tau, z)$,
        \begin{equation}\label{eq:signed-superposition-timevelocity-condition}
            \tau'(s)=\sigma(\gamma(s))\in \{\pm 1\}\qquad \text{for a.e.~$s\in (0,1)$}\,.
        \end{equation}

        \smallskip
        \item [(ii)] For every $s\in [0,1]$ we have
        \begin{equation}\label{eq:signed-superposition-mass-condition}
            (\mathrm{e}_{s})_{\#}\eta=|\rho|\,,
        \end{equation}
        where $\mathrm{e}_{s}(\gamma, \xi):= \gamma(s)$ is the evaluation map at time $s$.
    \end{itemize}
\end{lemma}

\begin{proof}
We first extend $\rho$, $\sigma$ and $b$ by zero outside $[0,1]\times\T^d$ so that they are defined on the domain without boundary $\Omega=\R\times\T^d$. We define $B:=(\sigma,\sigma b):\Omega\to\R^{d+1}$. Since $|\rho|$ is finite and $b\in L^1(|\rho|)$, we have $B\in L^1(|\rho|)$. Since $B|\rho|=(\rho,b\rho)$ and $\rho$ solves the continuity equation in $(0,1)$ with zero traces at $t=0,1$, we have
$$\diver_{t,x}(B|\rho|)=0\qquad \text{in }\mathcal{D}'(\Omega)\,.$$
Introducing the auxiliary independent variable $s\in\R$, we deduce that $\partial_s|\rho|+\diver_{t,x}(B|\rho|)=0$ in the sense of distributions in $\R\times\R\times\T^d$. Hence, the superposition principle for the stationary non-negative solution $|\rho|$ gives a measure
$$\eta \in \mathcal{M}_{+}\left(C([0,1];[0,1]\times \T^{d})\times ([0,1]\times \T^{d})\right)\,,$$
concentrated on the set $\Gamma_{B}$ of integral curves of $B$, and such that
\begin{equation}\label{eq:marginal-condition-proof-signed-superposition}
    (\mathrm{e}_s)_\# \eta=|\rho| \qquad \forall\, s\in [0,1]\,.
\end{equation}
Now, note that any $(\gamma, \xi)\in \Gamma_{B}$ with $\gamma=(\tau, z)$ and $\xi=(t_{0}, x_{0})$ satisfies
\begin{gather*}
    \tau'(s)=\sigma(\gamma(s))\,,\quad z'(s)=\tau'(s)b(\tau(s), z(s))\qquad \text{for a.e.~$s\in (0,1)$}\,,\\
    \tau(0)=t_{0}\,,\qquad z(0)=x_{0}\,.
\end{gather*}
Thus, it only remains to show that for $\eta$-a.e.~$(\gamma, \xi)$, $|\sigma(\gamma(s))|=1$ for a.e.~$s\in (0,1)$.
To do this, it suffices to consider the set $E:=\{(t,x):|\sigma(t,x)|\ne 1\}$. Since $|\rho|(E)=0$, testing \eqref{eq:marginal-condition-proof-signed-superposition} with $\mathbbm{1}_{E}$ gives
\begin{equation*}
    \eta(\{(\gamma, \xi):\gamma(s)\in E\})=0\qquad \forall\, s\in [0,1]\,,
\end{equation*}
and Fubini's theorem concludes the proof.
\end{proof}

\begin{remark}
    For any bounded measurable function $f:[0,1]\times \T^{d}\to \R$, applying \eqref{eq:signed-superposition-mass-condition} for every $s\in [0,1]$ with test function $f \sigma$, and integrating in $s$, we deduce
    \begin{equation*}
        \int_{0}^{1}\int_{\T^{d}}f \dd \rho_{t} \dd t =\int_{0}^{1}\int_{\Sigma_{b}}f(\gamma(s))\sigma (\gamma(s)) \dd \eta(\gamma, \xi) \dd s\,.
    \end{equation*}
    Condition \eqref{eq:signed-superposition-timevelocity-condition} and the area formula  then give
    \begin{equation*}
        \int_{0}^{1}\int_{\T^{d}}f \dd \rho_{t} \dd t =\int_{0}^{1}\int_{\Sigma_{b}}\sum_{s\in \tau^{-1}(t)}f(t, z(s))\tau'(s) \dd \eta(\gamma, \xi) \dd t\,.
    \end{equation*}
    In other words, for a.e.~$t\in (0,1)$ we have
    \begin{equation}\label{eq:representation-sum-signed-deltas}
        \rho_t  = \int_{\Sigma_b} \sum_{s\in \tau^{-1}(t)} \delta_{z(s)} \tau' (s) \dd \eta (\gamma,\xi)\,.
    \end{equation}
    The meaning of the representation formula \eqref{eq:representation-sum-signed-deltas} is the following: for a.e.~$t\in(0,1)$, almost every forward-backward curve selected by $\eta$ contributes to $\rho_{t}$ as a finite sum of signed deltas placed at the crossings of the curve with the time slice $t$. Each crossing is counted with positive sign if it happens from left to right, and with negative sign otherwise. \fr
\end{remark}

\begin{remark}\label{rmk:reparametrization-zero-endpoints}
    The typical application of Lemma \ref{lem:superposition-signed} will be as follows. Suppose we want to prove that the continuity equation \eqref{eq:continuity} is well-posed for density and velocity field in a given spatial regularity class. A solution $\tilde{\rho}$ with $\tilde{\rho}(0,\cdot)\equiv 0$ with velocity field $\tilde{b}$ can be transformed, after rescaling and time reflection, into a solution $\rho$ with $\rho(0,\cdot)\equiv \rho(1,\cdot)\equiv 0$ for a velocity field $b$, where $\rho$ and $b$ belong to the same regularity class as $\tilde{\rho}$ and $\tilde{b}$ respectively. This can be done for instance by defining
    \begin{equation*}
        \rho(t,x):=
        \begin{cases}
            \tilde{\rho}(2t, x)\quad &\text{for $t\in [0,1/2)$}\,,\\
            \tilde{\rho}(2-2t, x)\quad &\text{for $t\in [1/2,1]$}\,,
        \end{cases}\qquad
        b(t,x):=
        \begin{cases}
            2\tilde{b}(2t, x)\quad &\text{for $t\in [0,1/2)$}\,,\\
            -2 \tilde{b} (2-2t, x)\quad &\text{for $t\in [1/2,1]$}\,.
        \end{cases}
    \end{equation*}
    Lemma \ref{lem:superposition-signed} then gives a decomposition of $\rho$ in terms of forward-backward trajectories of $b$, which also gives useful information on the original solution $\tilde{\rho}$. \fr
\end{remark}

\subsection{The asymmetric Lusin--Lipschitz inequality}
We now prove a version of the asymmetric Lusin--Lipschitz inequality of \cite{BCDL21} that retains a local average of the gradient.
The result is based on Morrey's exchange region trick, which in our context reads  as follows: given $v\in W^{1,1}(\T^{d};\R^{m})$, we use its precise representative at spatial Lebesgue points and let $\mathcal N_v$ be the negligible set where either $v$ has no Lebesgue value or the Hardy--Littlewood maximal function $M|Dv|$ is infinite.  For any $x\neq y$ in $\T^{d} \setminus \mathcal N_v$,
\begin{equation}\label{eq:Morrey-trick}
    |v(x)-v(y)|\le C_{d}\int_{B_{|x-y|}(x)\cap B_{|x-y|}(y)}\left(\frac{1}{|z-x|^{d-1}}+\frac{1}{|z-y|^{d-1}}\right)| Dv (z)| \dd z\,.
\end{equation}

\smallskip
\begin{lemma}\label{lemma:morrey}
Let $p \geq1$ and $v\in W^{1,p}(\T^{d};\R^{m})$. Fix a Lebesgue value representative of $v$.
\begin{itemize}

\smallskip
    \item[(i)] If $p>d$,
     for every $x\neq y$ in $\T^{d}$,
    \begin{equation*}
         |v(x)-v(y)| \le C_{d,p} \left(\fint_{B_{|x-y|}(x)}| Dv |^p \dd z\right)^{1/p}|x-y|\,.
    \end{equation*}

\smallskip
    \item[(ii)] If $p\in [1,d]$, fix $\alpha\in[0,1)$ such that $\alpha\le p/d$, and set $\nu:= \max\{1,d\alpha\}$.
    Then, there exists a negligible set $\mathcal N_v \subset \T^{d}$ such that,
    for every $x\neq y$ in $\T^{d} \setminus \mathcal N_v$,
    \begin{equation*}
        |v(x)-v(y)|\le C_{d,p,\alpha}\left(\fint_{B_{|x-y|}(x)}| Dv |^\nu \dd z\right)^{\alpha/\nu}
        \left(M| Dv |(x)^{1-\alpha}+M| Dv |(y)^{1-\alpha}\right)|x-y|\,.
    \end{equation*}
\end{itemize}
\end{lemma}

\begin{proof}
Let $\mathcal N_v \subset \T^{d}$ be a negligible set outside which \eqref{eq:Morrey-trick} holds, fix $x\neq y$ in $\T^{d}\setminus \mathcal N_v$ and call $r:=|x-y|$.
If $p>d$, H\"older's inequality yields
\begin{align*}
    \int_{B_{r}(x)\cap B_{r}(y)}\left(\frac{1}{|z-x|^{d-1}}+\frac{1}{|z-y|^{d-1}}\right)| Dv (z)| \dd z&\le C_{d,p}\lVert Dv \rVert_{L^{p}(B_{r}(x))}\left(\int_{0}^{r}\rho^{-\frac{d-1}{p-1}} \dd \rho\right)^{1/p'}\\
    &\le C_{d,p}r\left(\fint_{B_{r}(x)}| Dv |^p \dd z\right)^{1/p}\,.
\end{align*}
This proves point $(i)$.

 Let now $p\in [1, d]$, $\alpha\in [0,1)$ such that $\alpha\le p/d$, and $\nu:= \max\{1,d \alpha\}$. Let $a$ be either $x$ or $y$. For $\varepsilon\in(0,1]$ to be chosen later, a dyadic decomposition bounds
\begin{align*}
    \int_{B_{\eps r}(a)} \frac{|Dv(z)|}{|z-a|^{d-1}} \dd z &= \sum_{k\ge 0} \int_{B_{2^{-k}\eps r}(a)\setminus B_{2^{-k-1}\eps r}(a)} \frac{|Dv(z)|}{|z-a|^{d-1}} \dd z \\
    &\le C_{d} \eps r \sum_{k\ge 0}2^{-k}\fint_{B_{2^{-k}\eps r}(a)}| Dv | \dd z\le C_{d}\eps r M| Dv |(a)\,.
\end{align*}
On the other hand, for $\nu>1$, H\"older's inequality gives
\begin{align*}
    \int_{\left(B_{r}(x)\cap B_{r}(y)\right)\setminus B_{\eps r}(a)} \frac{|Dv(z)|}{|z-a|^{d-1}} \dd z&\le C_{d,p,\alpha}\lVert Dv \rVert_{L^{\nu}(B_{r}(x))}\left(\int_{\eps r}^{r}\rho^{-\frac{d-1}{\nu-1}} \dd \rho\right)^{1/\nu'}\\
    &\le C_{d,p,\alpha}\eps^{1-d/\nu}r\left(\fint_{B_{r}(x)}| Dv |^\nu \dd z\right)^{1/\nu}\,.
\end{align*}
  The same bound can be obtained for $\nu=1$, by bounding the kernel by $(\eps r)^{1-d}$. Optimizing the choice of $\eps$ as
\begin{equation*}
    \eps:= \min\left\{1, \left(\frac{\left(\fint_{B_{r}(x)}|Dv|^\nu \dd z\right)^{1/\nu}}{M|Dv|(a)} \right)^{\nu/d} \right\}
\end{equation*}
gives the bound
\begin{align*}
    \int_{B_{r}(x)\cap B_{r}(y)} \frac{|Dv(z)|}{|z-a|^{d-1}} \dd z &\le C_{d,p,\alpha}r\left(\eps M| Dv |(a)+\eps^{1-d/\nu}\left(\fint_{B_{r}(x)}| Dv |^\nu \dd z\right)^{1/\nu}\right)\\
    &\le C_{d,p,\alpha} r \left(\fint_{B_{r}(x)}| Dv |^\nu \dd z\right)^{\alpha/\nu}\left(M| Dv |(a)\right)^{1-\alpha}\,.
\end{align*}
 Summing over $a\in \{x,y\}$ gives the desired conclusion of point $(ii)$. 
\end{proof}

\begin{remark}\label{rmk:Lusin-Lipschitz}
    Note that point $(ii)$ of Lemma \ref{lemma:morrey} implies \cite{BCDL21}*{Proposition 1.7}. In fact, for $p\in (1,d]$, $\alpha \in [0,p/d)$ and $\nu:= \max\{1,d\alpha\}<p$, defining $g:= \left(M| Dv |^{\nu}\right)^{1/\nu}$, we have
    \begin{equation*}
        \left(\fint_{B_{|x-y|}(x)}| Dv |^\nu \dd z\right)^{\alpha/\nu}
        \left(M| Dv |(x)^{1-\alpha}+M| Dv |(y)^{1-\alpha}\right)\le \left(g(x)+g(x)^{\alpha}g(y)^{1-\alpha}\right)\,.
    \end{equation*}
    Moreover, $\nu<p$ and the maximal inequality give $\lVert g\rVert_{L^{p}}\le C_{d,p,\alpha}\lVert Dv \rVert_{L^{p}}$. The advantage is to keep the integral term in the right-hand side, useful in the proof of Theorem \ref{thm:continuity-uniqueness}. Furthermore, if we replace the estimate in \cite{BCDL21}*{Proposition 1.7} with this asymmetric Lusin--Lipschitz inequality in the argument of \cite{BCDL21}, we deduce uniqueness of \emph{non-negative} solutions at the endpoint $\frac{1}{p}+\frac{1}{q}=1+\frac{1}{dq}$, with $(p,q)\neq (d,1)$. \fr
\end{remark}

\section{A counterexample to the superposition principle for signed solutions} \label{sec:counterexample}

To prove Theorem \ref{thm:main-superposition}, we construct a velocity field and a signed solution by using rescaled copies of single building blocks in countable disjoint space-time sets. The density remains uniformly bounded in $L^1$ because at most one copy is active at any time. However, a superposition measure on forward trajectories would have to assign mass at least $1/n$ to the trajectories in the $n$th set, forcing its total variation to be infinite.

\subsection{The building block}
Fix $p\in [1,d)$. Bruè, Colombo and Kumar constructed in \cite{BCK24}*{Theorem 2.1} a divergence-free velocity field
\begin{equation*}
    \tilde{B}\in C\left([0,1]; W^{1,p} (\R^d; \R^{d})\right) \cap C^0 \left([0,1]\times \R^d; \R^{d}\right)
\end{equation*}
and two distinct solutions
\begin{equation*}
    \tilde \rho^{1}, \tilde \rho^{2} \in L^{\infty}\left([0,1]; L^{1}(\R^{d})\right)\cap C_{w^{*}} \left([0,1]; \mathcal{M}(\R^d)\right)
\end{equation*}
of the continuity equation with velocity field $\tilde{B}$ and the same initial datum $\tilde{\rho}^{1}(0,\cdot)\equiv \tilde{\rho}^{2}(0,\cdot)$. Their construction also gives distinct $\tilde{\rho}^{1}(1,\cdot), \tilde{\rho}^{2}(1,\cdot)\in L^1(\R^d)$; see \cite{BCK24}*{Section 2.1, equations (2.2)--(2.3)}. Moreover,
\begin{equation*}
    \supp \tilde{B}(t,\,\cdot),\, \supp \tilde{\rho}^{1}(t,\,\cdot),\, \supp \tilde{\rho}^{2}(t,\,\cdot)\subseteq Q:= \left[-\frac{1}{2},\frac{1}{2}\right]^{d}\qquad \forall\, t\in [0,1]\,.
\end{equation*}
We use their result as a black box to define the basic building blocks of our construction.
\begin{proposition} \label{prop:building}
    Let $p\in [1,d)$. Then, there exist a divergence-free velocity field
    $$\bar B \in C\left(\R; W^{1,p}(\R^d; \R^{d})\right)\cap C^{0}\left(\R\times \R^{d}; \R^{d}\right)$$
    and a solution $\bar \rho \in L^{\infty}(\R;L^{1}(\R^{d}))\cap C_{w^{*}}\left(\R; \mathcal{M}(\R^d)\right)$ of the continuity equation with velocity field $\bar B$ such that $\bar{\rho}(t, \cdot)\equiv 0$ for all $t\in (0,1)^{c}$ and
    $$\| \bar{\rho}\|_{L^\infty([0,1]; L^1(\R^d))} =1\,.$$
    Moreover,
    \begin{equation*}
        \supp \bar B,\, \supp \bar \rho \subseteq [0,1]\times Q\,.
    \end{equation*}
\end{proposition}
\begin{proof}
    By linearity, $\tilde{\rho}:= \tilde{\rho}^{1}-\tilde{\rho}^{2}$ solves the continuity equation with velocity field $\tilde{B}$ and satisfies $\tilde{\rho}(0,\cdot)\equiv 0$. Since $\tilde{\rho}^{1}$ and $\tilde{\rho}^{2}$ are distinct, up to renormalizing we may assume that $\lVert \tilde{\rho}\rVert_{L^{\infty}_{t}L^{1}_{x}}=1$. We take $\theta\in C^{\infty}_{c}((0,1))$ with $0\leq\theta\leq1$, $\theta\equiv1$ on $(1/4,3/4)$.
    At $\theta=0$ and $\theta=1$ the traces are in $L^1$ by construction. We define
    \begin{equation} \label{eq:parametrization}
        \bar\rho(t,\cdot):= \tilde{\rho}(\theta(t),\cdot)\,,\quad \bar B(t,\cdot):= \theta'(t)\tilde{B}(\theta(t),\cdot)\qquad \forall\, t\in \R\,.
    \end{equation}
    It is straightforward to check that $\bar \rho$ and $\bar B$ satisfy all the required conditions.
\end{proof}

\subsection{The rescaling argument}
We rescale the building block in space and time and place countably many copies in disjoint spatial sets that are locally invariant under forward trajectories of the resulting Sobolev velocity field. Each copy contributes to the norm of any superposition measure provided by Ambrosio's superposition principle, and we will prove in the next subsection that the sum of these contributions diverges.

All sets lie in a single Euclidean coordinate chart of $\T^d$. For $n\ge1$, we set
\begin{equation}\label{eq:spatial-scales}
 x_n:=\left(\frac12+2^{-n-1},\frac12,\dots,\frac12\right)\,,
 \qquad r_n:=10^{-n}\,,
 \qquad Q_n:=x_n+r_nQ\,.
\end{equation}
It follows by the choice of the scales that we have
\begin{align}\label{eq:disjoint-Q}
   \bar Q_n\cap \overline{\bigcup_{k \neq n} Q_k} = \varnothing\,.
\end{align}
Let $c=(\log 2)/4$ and define
\begin{equation}\label{eq:time-scales}
 t_n=\frac12-\frac{c}{\log(n+1)}\,, \qquad \delta_n= t_{n+1}-t_n\,,
 \qquad I_n=[t_{2n},t_{2n+1}]\,.
\end{equation}
It is straightforward to check that there are two constants $C_{1},C_{2}>0$ such that
\begin{align}\label{eq:delta-n}
     \frac{C_{2}}{n \log^2 n} \leq \delta_{n}\leq \frac{C_{1}}{n \log^2 n} \qquad \forall\, n\geq2\,.
\end{align}
Moreover, $t_1=1/4$, $t_n\uparrow1/2$ and the intervals $I_n$ are pairwise disjoint:
\begin{align}\label{eq:disjoint-I}
     I_n \cap \overline{\bigcup_{k\neq n} I_k} =\varnothing\,.
\end{align}

Given $\bar B$ and $\bar \rho$ as in Proposition \ref{prop:building}, we define the following sequence of velocity fields and nontrivial solutions:
\begin{equation}\label{eq:scaled-pulses}
 \begin{aligned}
 b^{(n)}(t,x)&:=\frac{r_n}{\delta_{2n}}
 \bar B\left(\frac{t-t_{2n}}{\delta_{2n}},\frac{x-x_n}{r_n}\right)\,,\\
 \rho^{(n)}(t,x)&:=\frac{1}{n r_n^d}
 \bar\rho\left(\frac{t-t_{2n}}{\delta_{2n}},\frac{x-x_n}{r_n}\right)\,.
 \end{aligned}
\end{equation}
Note that $b^{(n)}$ is divergence-free, $\rho^{(n)}$ solves the continuity equation with velocity $b^{(n)}$, and
$$\supp \rho^{(n)},\, \supp b^{(n)} \subset I_n \times Q_n \subset [0,1] \times \T^d \qquad \forall\, n \ge 1\,.$$
Moreover,
\begin{equation*}
    \|\rho^{(n)} \|_{L^\infty_t L^1_x} = \frac{1}{n}\,.
\end{equation*}
We finally define
\begin{equation}\label{eq:series}
 b:=\sum_{n\ge1}b^{(n)}\,,\qquad \rho:=\sum_{n\ge1}\rho^{(n)}\,.
\end{equation}
Note that for every $(t,x)$, at most one of the terms in the series above may be nonzero due to the disjoint property of both spatial and temporal supports.
It is straightforward to verify the following lemma.
\begin{lemma} \label{lemma:properties-counterexample}
    The following hold:
    \begin{itemize}

    \smallskip
        \item [(i)] The field $b$ belongs to $C\left([0,1]; W^{1,p}(\T^{d};\R^{d})\right)\cap C^{0}\left([0,1]\times \T^{d}; \R^{d}\right)$ and is divergence-free.

        \smallskip
         \item [(ii)] The density $\rho$ belongs to $L^{\infty}\left([0,1]; L^{1}(\T^{d})\right)\cap C_{w^{*}}\left([0,1]; \mathcal{M} (\T^d)\right)$, is a weak solution of the continuity equation with velocity field $b$, and $\rho (0, \cdot)\equiv \rho (1, \cdot)\equiv 0$.

         \smallskip
        \item [(iii)] For any integral curve $\gamma$ of $b$ we have
        $$\gamma(t) \in Q_n \iff \gamma(0) \in Q_n \qquad \forall\, t \in [0,1]\,,\quad \forall\, n \ge 1\,.$$
    \end{itemize}
\end{lemma}

\begin{proof}
    To prove $(i)$ note that rescaling gives
    \begin{equation*}
        \sup_{n\ge 1}\left(\lVert b^{(n)}\rVert_{C_{t}W^{1,p}_{x}}+ \lVert b^{(n)}\rVert_{C_{t,x}}\right)\le \sup_{n\ge 1} \left(\frac{r_{n}^{d/p}}{\delta_{2n}}\lVert \bar B\rVert_{C_{t}W^{1,p}_{x}}+ \frac{r_{n}}{\delta_{2n}}\lVert \bar B\rVert_{C_{t,x}}\right)<\infty\,.
    \end{equation*}
     The two ratios on the right-hand side tend to zero as $n\to\infty$. Since the supports of the $b^{(n)}$ are pairwise disjoint and each $b^{(n)}$ is divergence-free, we obtain the desired regularity of $b$.

    For $(ii)$, the temporal supports of the $\rho^{(n)}$ are pairwise disjoint and $\lVert\rho^{(n)}\rVert_{L^{\infty}_{t}L^{1}_{x}}=1/n\to0$, therefore $\rho \in C_{w^{*}}([0,1]; \mathcal{M}(\T^{d}))$ and
    \begin{equation*}
        \lVert \rho\rVert_{L^{\infty}_{t}L^{1}_{x}}\le \sup_{n\ge 1}\lVert \rho^{(n)}\rVert_{L^{\infty}_{t}L^{1}_{x}}=1\,.
    \end{equation*}
    This gives the desired regularity of $\rho$.
    Similarly, $\rho(0, \cdot)\equiv \rho (1, \cdot)\equiv 0$ thanks to the support property of $\rho^{(n)}$ and $\bigcup_{n=1}^\infty I_n \subset [1/4,3/4]$. Finally $\rho$ is a weak solution of the continuity equation with velocity field $b$. Indeed, for any $N\ge 1$, and any $\psi \in C^{\infty}_{c}((0,1)\times \T^{d})$ we have
    \begin{equation*}
        \int_{\R}\int_{\T^{d}} \sum_{n=1}^{N}\rho^{(n)}\left(\partial_{t}\psi+ D \psi\cdot \sum_{n=1}^{N}b^{(n)}\right) \dd x \dd t =0\,,
    \end{equation*}
    because $\partial_{t}\rho^{(n)}+\diver(\rho^{ ( n) }b^{(n)})=0$ and terms of different order have disjoint supports. Passing to the limit uniformly for the field and in $L^{1}$ for the density gives the claim.

    For point $(iii)$, we just need to observe that because of \eqref{eq:disjoint-Q} and
    $$\supp b^{(n)}\subset [0,1] \times Q_n\,,$$
    each subset $\bar Q_n \subset \T^d$ is invariant by any integral curve of $b$.
\end{proof}

\subsection{Proof of Theorem \ref{thm:main-superposition}}
We suppose by contradiction that there exists a superposition measure $\eta \in \mathcal{M} (C([0,1]; \T^d) \times \T^d)$ supported in $\Gamma_b$ and such that $(e_t)_\# \eta = \rho_t$ for every $t \in [0,1]$. 

For any $n\ge 1$ we set $\Gamma_{b, Q_n}:= \{ (\gamma, x_{0}) \in \Gamma_b: x_{0} \in Q_n\}$ and we observe that due to point $(iii)$ in Lemma \ref{lemma:properties-counterexample}, for any $t\in [0,1]$,
\begin{equation*}
    \Gamma_{b, Q_n}= \Gamma_b\cap e_0^{-1}(Q_n)= \Gamma_b\cap e_t^{-1}(Q_n)\,.
\end{equation*}
As a consequence, the following holds:
\begin{equation}\label{eq:splitting-of-superposition}
    (e_t)_\# \left( \eta \res \Gamma_{b, Q_n}  \right) = \rho_t \res Q_n\qquad \forall\, t\in [0,1]\,.
\end{equation}
Indeed, for any Borel set $E\subseteq \T^d$,
\begin{align*}
    \left [(e_t)_\#\left (\eta\res \Gamma_{b,Q_n}\right)\right ](E) = \eta\left (\Gamma_{b,Q_n}\cap e_t^{-1}(E)\right)= \eta\left(e_t^{-1}(E\cap Q_n)\right)=(\rho_t\res Q_n)(E)\,,
\end{align*}
where we have used $(e_t)_\#\eta=\rho_t$.

By \eqref{eq:splitting-of-superposition} and the monotonicity of total variation under push-forward we obtain
$$|\eta| (\Gamma_{b, Q_n})\geq \sup_{t\in [0,1]} |(e_t)_\# \left( \eta \res \Gamma_{b, Q_n} \right) | (\T^d) = \sup_{t\in [0,1]} |\rho_t \res Q_n| (\T^d) = \sup_{t\in [0,1]}|\rho^{(n)}_{t}|(\T^{d})=\frac{1}{n}\,.$$
Then, countable additivity gives
\begin{align*}
     |\eta| (\Gamma_b) & \geq \sum_{n=1}^{\infty} |\eta| (\Gamma_{b, Q_n}) \geq \sum_{n=1}^\infty \frac{1}{n}=\infty\,.
\end{align*}
Thus $\eta$ is not a finite measure, a contradiction.

\section{Forward-backward trajectories and uniqueness for the continuity equation} \label{sec:forward-backward}

In this section we prove Theorems \ref{thm:continuity-uniqueness} and \ref{thm:ae-triviality-p>d}. We first reduce uniqueness to the triviality of almost every forward-backward trajectory in the decomposition of a signed solution. To establish triviality, we compare each such curve with a trajectory of the regular Lagrangian flow by estimating the optimal matching cost on each time slice.

\subsection{A general criterion for uniqueness}

We first prove a general uniqueness result for solutions of the continuity equation, assuming that forward-backward trajectories are trivial.

\begin{lemma} \label{lemma:main}
Let $b, \rho$, and $\eta$ be as in Lemma \ref{lem:superposition-signed}. Suppose that for $\eta$-a.e.~$(\gamma, \xi)\in \Sigma_{b}$, the forward-backward curve $\gamma$ is trivial according to Definition \ref{d:triviality}. Then $\rho \equiv 0$.
\end{lemma}

\begin{proof}
    Let $\sigma:[0,1]\times \T^{d}\to \{-1,0,1\}$ be such that $\rho=\sigma |\rho|$, as in Lemma \ref{lem:superposition-signed}.
    Take $(\gamma, \xi)\in \Sigma_{b}$ with $\gamma=(\tau, z)$ such that $\tau'(s)=\sigma(\gamma(s))\in \{\pm 1\}$ for a.e.~$s\in (0,1)$, and let $Y$ be a classical trajectory for which $z(s)=Y(\tau(s))$ for all $s\in [0,1]$. Then
    \begin{align*}
        1=\int_{0}^{1}\sigma(\tau(s), z(s))\tau'(s) \dd s &=\int_{0}^{1}\sigma (\tau(s), Y(\tau(s)))\tau'(s) \dd s \\
        &=\int_{\tau(0)}^{\tau(1)}\sigma (t,Y(t)) \dd t \le |\tau(1)-\tau(0)|\,.
    \end{align*}
    This shows that for $\eta$-a.e.~$(\gamma, \xi)\in \Sigma_{b}$, at least one of $\tau(0)$ and $\tau(1)$ belongs to $(0,1)^{c}$. However, using $(\mathrm{e}_{0})_{\#}\eta=(\mathrm{e}_{1})_{\#}\eta= |\rho|$ and the fact that $\rho$ vanishes identically outside of $(0,1)$ we get
    \begin{equation*}
        \eta(\Sigma_{b})\le \eta\left(\mathrm{e}_{0}^{-1}((0,1)^{c}\times \T^{d})\right)+\eta\left(\mathrm{e}_{1}^{-1}((0,1)^{c}\times \T^{d})\right)= 2\int_{(0,1)^{c}}\int_{\T^{d}} \dd |\rho_{t}| \dd t =0\,.
    \end{equation*}
    Thus $\eta\equiv 0$ and therefore $\rho\equiv 0$.
\end{proof}

\subsection{Quantitative estimates for forward-backward trajectories}
In this subsection, we establish quantitative estimates on the distance between a classical trajectory and a forward-backward trajectory intersecting at some point in space-time.

\subsubsection*{The general setting}\label{sec:general-setting}
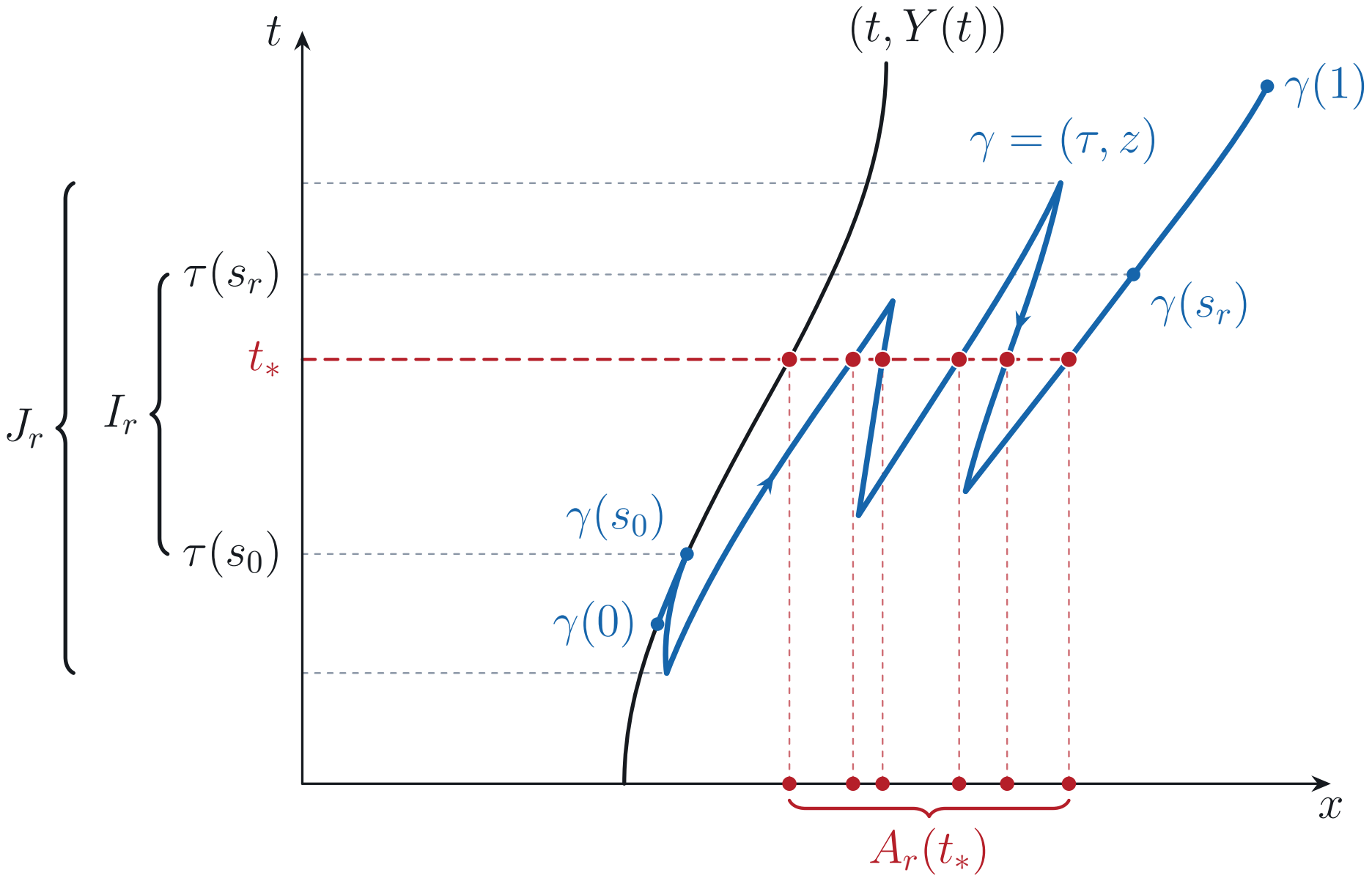
\begin{figure}[htbp]
  \centering
  \resizebox{.75\linewidth}{!}{%
    \begin{tikzpicture}[matching slices]
      \coordinate (O) at (0,0);
      \coordinate (G0) at (3.85,1.73);
      \coordinate (Gs0) at (4.17,2.49);
      \coordinate (Gsr) at (9.01,5.52);
      \coordinate (G1) at (10.46,7.56);

      \coordinate (P1) at (5.28,4.60);
      \coordinate (P2) at (5.97,4.60);
      \coordinate (P3) at (6.29,4.60);
      \coordinate (P4) at (7.12,4.60);
      \coordinate (P5) at (7.64,4.60);
      \coordinate (P6) at (8.31,4.60);

      \coordinate (LowLeft) at (3.95,1.20);
      \coordinate (UpperLeft) at (6.40,5.23);
      \coordinate (LowMiddle) at (6.03,2.91);
      \coordinate (UpperRight) at (8.22,6.51);
      \coordinate (LowRight) at (7.19,3.17);

      \foreach \p in {LowLeft,Gs0,Gsr,UpperRight}
        \draw[matching guide] (O |- \p) -- (\p);
      \draw[matching alpha edge,matching dashed,line width=.95pt]
        (O |- P6) -- (P6);
      \foreach \p in {P1,P2,P3,P4,P5,P6}
        \draw[matching guide,draw=MatchingRed!65] (\p) -- (\p |- O);

      \def\MatchingYPath{%
        (3.49,0) .. controls (3.49,.57) and (3.62,1.14) .. (3.85,1.73)
        .. controls (3.95,1.98) and (4.05,2.23) .. (4.17,2.49)
        .. controls (4.53,3.27) and (4.94,3.98) .. (5.28,4.60)
        .. controls (5.45,4.91) and (5.60,5.22) .. (5.74,5.52)
        .. controls (6.08,6.25) and (6.33,7.02) .. (6.33,7.81)%
      }
      \draw[matching branch] \MatchingYPath;

      \draw[matching curve] (G0)
        .. controls (3.95,1.98) and (4.05,2.23) .. (Gs0)
        .. controls (4.01,2.13) and (3.90,1.60) .. (LowLeft);
      \draw[matching curve,trajectory arrow=.52] (LowLeft)
        .. controls (4.38,2.32) and (5.26,3.61) .. (P2)
        .. controls (6.12,4.81) and (6.26,5.02) .. (UpperLeft);
      \draw[matching curve] (UpperLeft) -- (P3) -- (LowMiddle);
      \draw[matching curve] (LowMiddle) -- (P4)
        .. controls (7.58,5.31) and (7.99,5.99) .. (UpperRight);
      \draw[matching curve,trajectory arrow=.48] (UpperRight)
        .. controls (8.10,5.89) and (7.86,5.22) .. (P5)
        .. controls (7.50,4.21) and (7.29,3.61) .. (LowRight);
      \draw[matching curve] (LowRight) -- (P6) -- (Gsr)
        .. controls (9.49,6.16) and (10.14,6.95) .. (G1);

      \draw[matching axis] (O) -- (0,8.16);
      \draw[matching axis] (O) -- (11.15,0);
      \node[matching axis label,left=5pt] at (0,8.16) {$t$};
      \node[matching axis label,anchor=north] at (11.15,-.11) {$x$};

      \foreach \p in {P1,P2,P3,P4,P5,P6} {
        \node[matching point,fill=MatchingRed] at (\p) {};
        \node[matching point,fill=MatchingRed,draw=none,minimum size=4.4pt]
          at (\p |- O) {};
      }
      \foreach \p in {G0,Gs0,Gsr,G1}
        \node[matching point,fill=MatchingBlue,draw=none,minimum size=4.2pt]
          at (\p) {};

      \node[matching axis label,left=5pt] at (0,2.49) {$\tau(s_0)$};
      \node[matching axis label,left=5pt] at (0,5.52) {$\tau(s_r)$};
      \node[matching axis label,left=5pt,text=MatchingRed] at (0,4.60)
        {$t_\ast$};

      \node[matching axis label,above] at (6.78,7.88) {$(t,Y(t))$};
      \node[matching curve label] at (8.26,6.97) {$\gamma=(\tau,z)$};
      \node[matching curve label,left=5pt] at (G0) {$\gamma(0)$};
      \node[matching curve label,above left=3pt and 5pt] at (Gs0)
        {$\gamma(s_0)$};
      \node[matching curve label,below right=1pt and 4pt] at (Gsr)
        {$\gamma(s_r)$};
      \node[matching curve label,right=4pt] at (G1) {$\gamma(1)$};

      \draw[matching branch,decorate,decoration={brace,amplitude=5pt}]
        (-2.48,1.20) -- (-2.48,6.51)
        node[midway,left=7pt,matching axis label] {$J_r$};
      \draw[matching branch,decorate,decoration={brace,amplitude=5pt}]
        (-1.46,2.49) -- (-1.46,5.52)
        node[midway,left=7pt,matching axis label] {$I_r$};

      \draw[matching alpha edge,line width=1pt,decorate,
        decoration={brace,mirror,amplitude=5pt}]
        (5.28,-.18) -- (8.31,-.18)
        node[midway,below=7pt,matching axis label,text=MatchingRed]
          {$A_r(t_\ast)$};
    \end{tikzpicture}%
  }

  \caption{%
    The forward-backward trajectory $\gamma=(\tau,z)$ meets the classical
    trajectory $(t,Y(t))$ at $\gamma(0)$ and follows it up to $\gamma(s_0)$. 
    In the example shown, $D(s_r)=r$, and we indicate the intervals $I_r$
    and $J_r$. At the fixed time $t_*$, we mark the six points of $A_r(t_*)$ as defined in \eqref{eq:two-curves-set-Ar}.
  }
  \label{fig:comparison_curves}
\end{figure}

Let $b:[0,1]\times \T^{d}\to \R^{d}$ be a Borel vector field. We consider absolutely continuous $Y:[0,1]\to \T^{d}$ and $\gamma=(\tau, z):[0,1]\to [0,1]\times \T^{d}$ such that
\begin{equation}\label{eq:two-curves-equations}
    Y'(t)= b(t, Y(t))\quad \text{for a.e.~} t\in (0,1)\,,\qquad z'(s)=\tau'(s)b(\tau(s), z(s))\quad \text{for a.e.~} s\in (0,1)\,,
\end{equation}
namely: $Y$ is a classical trajectory of $b$ and $\gamma$ is a forward-backward trajectory. We also assume that the two \lq\lq intersect'', i.e.
\begin{equation}\label{eq:two-curves-intersection}
    z(0)=Y(\tau(0))\,.
\end{equation}
We let $D:[0,1]\to [0,\infty)$ be the continuous function measuring the distance between $\gamma$ and the corresponding reparametrization of $Y$:
\begin{equation}\label{eq:two-curves-distance}
    D(s):= |z(s)-Y(\tau(s))|\,.
\end{equation}
Note that $D(0)=0$ by the initial condition. For every $r\ge 0$, we let $s_{r}\in [0,1]$ be the first time at which $D$ exceeds $r$, i.e.
\begin{equation}\label{eq:two-curves-sr}
    s_{r}:= \inf \{s\in [0,1]: D(s)>r\}\,,
\end{equation}
where, by convention, we set $s_{r}=1$ if $D\le r$. We note that $r\mapsto s_{r}$ is nondecreasing and $s_{r}\to s_{0}$ as $r\to 0^{+}$, due to the continuity of $D$. The corresponding physical time is $\tau(s_r)$. For $r>0$ we define the intervals
\begin{equation}\label{eq:two-curves-intervals}
    I_{r}:= [\min\{\tau(s_0),\tau(s_r)\}, \max\{\tau(s_0), \tau(s_r)\}]\,,\qquad J_{r}:= \tau([s_{0}, s_{r}])\,.
\end{equation}
Figure~\ref{fig:comparison_curves} illustrates the setting described above.

\subsubsection*{The optimal matching cost}
For a finite set $A=\{a_1,\dots,a_{2N}\}$ of points in $\T^d$ with even cardinality $2N$, we let $\mathcal S_{2N}$ denote the permutations of $\{1,\dots,2N\}$ and we define  
the optimal matching cost by
\begin{equation} \label{eq:distance}
    \mathcal W(A):=\min_{\sigma\in\mathcal S_{2N}}
    \sum_{i=1}^{N}|a_{\sigma(2i-1)}-a_{\sigma(2i)}|\,.
\end{equation}
For a minimizing permutation $\sigma$, we call the pairs
$(\bar x_i,\bar y_i):=(a_{\sigma(2i-1)},a_{\sigma(2i)})$, $1\le i\le N$, an optimal matching of $A$. We set $\mathcal W(\varnothing)=0$.

 The crucial observation is not to try to close a Gr\"onwall-type argument in the variable $s$ by differentiating the function $D$, but rather in the physical time variable $t= \tau (s)$. However, the function $\tau$ is not monotone in general and therefore $\tau^{-1}(t)$ may contain multiple elements. We compare $Y(t)$ with the points $z(s)$ visited at time $t$ for $s\in\tau^{-1}(t)\cap[s_0,s_r]$. If this fiber is infinite, we set $A_r(t)=\varnothing$. By the one-dimensional area formula, this occurs only on a null set of times. For all other $t$, we define
\begin{equation}\label{eq:two-curves-set-Ar}
    A_{r}(t):=
    \begin{cases}
    \bigl\{x\in\T^d:\#\bigl(\gamma^{-1}(t,x)\cap[s_0,s_r]\bigr)\text{ is odd}\bigr\}
        \mathbin{\Delta}\{Y(t)\} \qquad& t\in I_r\,,\\
    \bigl\{x\in\T^d:\#\bigl(\gamma^{-1}(t,x)\cap[s_0,s_r]\bigr)\text{ is odd}\bigr\}
        \qquad& t\in\R\setminus I_r\,.
    \end{cases}
\end{equation}
In the following technical lemma, we show that for almost every $t$, $A_{r}(t)$ is a finite set with even cardinality, and the optimal matching cost $t\mapsto \mathcal{W}(A_{r}(t))$ can be differentiated almost everywhere.

\begin{lemma}\label{lem:technical-derivative-matching}
Let $b:[0,1]\times \T^{d}\to \R^{d}$ be a Borel vector field, and let $Y:[0,1]\to \T^{d}$ and $\gamma=(\tau, z):[0,1]\to [0,1]\times \T^{d}$ be absolutely continuous curves satisfying \eqref{eq:two-curves-equations}-\eqref{eq:two-curves-intersection}. Let $D$ be defined in \eqref{eq:two-curves-distance} and assume that $M:=\sup_{s\in [0,1]}D(s)>0$. Given $r\in (0,M)$, consider $s_{r}, I_{r}, J_{r}$, and $A_{r}$ defined in \eqref{eq:two-curves-sr}-\eqref{eq:two-curves-set-Ar}. The following hold:
    \begin{itemize}

    \smallskip
        \item [(i)] For almost every $t\in \R$, $A_{r}(t)$ is a finite set with even cardinality $\# A_{r}(t)=2N_{r}(t)$.

        \smallskip
        \item [(ii)] The almost everywhere defined function $W_{r}(t):=\mathcal{W}(A_{r}(t))$ has an absolutely continuous representative on each component of  $\R\setminus \{\tau(s_r)\}$ whose derivative can be bounded as follows:
        \begin{equation}\label{eq:derivative-optimal-matching}
            |W_{r}'(t)|\le \sum_{i=1}^{N_{r}(t)}|b(t, \bar{x}_{i})-b(t,\bar{y}_{i})|\qquad \text{for a.e.~} t\in (0,1)\,,
        \end{equation}
        where $\{(\bar{x}_{i}, \bar{y}_{i})\}_{i=1}^{N_{r}(t)}$ is any optimal matching of $A_{r}(t)$.

        \smallskip
        \item [(iii)] $W_{r}$ vanishes identically in $\R\setminus J_{r}$. Moreover, its one-sided limits at $\tau(s_{r})$ satisfy
        \begin{equation}\label{eq:onesided-limits-technical-lemma}
            \lim_{t\downarrow\tau(s_r)}W_r(t)+\lim_{t\uparrow\tau(s_r)}W_r(t)\ge r\,.
        \end{equation}
    \end{itemize}
\end{lemma}

\begin{proof}
    We define $\ell:=s_r -s_0$, $\varepsilon:=\sign\bigl(\tau(s_r)-\tau(s_0)\bigr)$,  and $L:=\ell+|\tau(s_r)-\tau(s_0)|$, and we define the curve $(T,Z):[0,L]\to [0,1]\times \T^{d}$ by first following $\gamma$ backwards on $[s_0,s_r]$ and then following $Y$ from $\tau(s_0)$ to $\tau(s_r)$:
$$
(T(s),Z(s)):=
\begin{cases}
\bigl(\tau(s_r-s),z(s_r-s)\bigr)
\qquad &0\le s\le \ell\,,
\\
\bigl(\tau(s_0) + \varepsilon(s-\ell), Y (\tau(s_0) + \varepsilon(s-\ell)) \bigr)
\qquad & \ell \le s\le L\,.
\end{cases}
$$
The first piece runs backward from $(\tau(s_r),z(s_r))$ to
$(\tau(s_0),z(s_0))$. The second runs from that point to
$(\tau(s_r), Y (\tau(s_r)))$, in either time direction. Since $D (s_0) = 0$, the concatenated curve is absolutely continuous.  Moreover, 
\begin{equation}\label{eq:trajectory-identities-technical-lemma}
    T(0)=T(L)=\tau(s_r)\,,\qquad Z'(s)=T'(s)b(T(s),Z(s))\quad\text{for a.e.~} s\in (0,L)\,.
\end{equation}
Let $G(t)=\sum_{s\in T^{-1}(t)}|b(t,Z(s))|$ for $t\in[0,1]$, and extend $G$ by zero outside $[0,1]$. The area formula gives
$$
 \int_0^1G(t) \dd t =\int_0^L|Z'(s)| \dd s <\infty\,.
$$
We say that a time $t \notin\{\tau(s_0),\tau(s_r)\}$ is regular if its fiber $T^{-1}(t)$ is finite and every $s \in T^{-1} (t)$ is an interior differentiability point of $T,Z$, a Lebesgue point of $|Z'|$, has $T'(s)\ne0$, and satisfies the trajectory identities in \eqref{eq:trajectory-identities-technical-lemma}. We observe that a.e.~$t\in \R$ is regular: the area formula gives finite fibers and a negligible image of $\{T'=0\}$, while the absolutely continuous map $T$ maps null sets to null sets. At each preimage of a regular level $t$, $T-t$ changes sign. Since $T(0)=T(L)\ne t$, the number of preimages is even. We write
\begin{equation*}
    T^{-1}(t)= \{s_{i}(t)\}_{i=1}^{2M(t)}\,,\qquad  M(t)\in \N_0\,.
\end{equation*}
The second piece contributes $Y(t)$ precisely for $t\in I_r$. Deleting coincident pairs from $(Z(s))_{s\in T^{-1}(t)}$ therefore leaves $A_r(t)$ with even cardinality, proving $(i)$. These deletions preserve the minimum cost. 
Also note that $T([0,L])\subseteq J_{r}$, therefore $A_{r}(t)=\varnothing$ and $W_{r}(t)=0$ for all $t\in \R\setminus J_{r}$. 

Next, we pass to the proof of absolute continuity of $W_{r}$ on each component of $\R\setminus\{\tau(s_r)\}$. Fix regular levels $\alpha<\beta$ on the same side of $\tau(s_r)$. We claim that
\begin{equation}\label{eq:claim-ac-technical-lemma}
    W_{r}(\beta) \leq W_{r}(\alpha) + \int_{\alpha}^{\beta} G(t) \dd t\,.
\end{equation}
The key idea is to use the curve $(T(s),Z(s))$ to construct a matching of $A_r(\beta)$ from an optimal matching of $A_r(\alpha)$, that is a competitor of an optimal matching of $A_r (\beta)$.
Since $\tau(s_{r})\notin [\alpha,\beta]$ and $\alpha, \beta$ are regular levels, then 
$$T^{-1} ([\alpha, \beta]) = 
\bigsqcup_{i=1}^m [u_i, v_i]
 $$
 is a finite disjoint union of closed intervals  whose endpoints constitute exactly the set $\{u_{i}\}_{i=1}^{m}\cup \{v_{i}\}_{i=1}^{m}=T^{-1}(\alpha)\cup T^{-1}(\beta)$.  
Up to renumbering, we may assume that $\{s_{i}(\alpha)\}_{i=1}^{2M(\alpha)}$ are ordered in such a way that 
\begin{equation}\label{eq:choice-ordering-fiber-alpha-technical-lemma}
    \sum_{k=1}^{M(\alpha)}|Z(s_{2k-1}(\alpha))-Z(s_{2k}(\alpha))|= W_{r}(\alpha)\,.
\end{equation}
We construct a graph $(V, E)$ with vertices $V=T^{-1}(\alpha)\cup T^{-1}(\beta)$ and set of edges $E$ given by 
\begin{equation*}
    E:=\left\{\{u_{i},v_{i}\}\right\}_{i=1}^{m}\cup \left\{\{s_{2k-1}(\alpha), s_{2k}(\alpha)\}\right\}_{k=1}^{M(\alpha)}\,.
\end{equation*}
An interval edge that coincides with a matching edge forms a component disjoint from $T^{-1}(\beta)$. In every component meeting $T^{-1}(\beta)$, the vertices in $T^{-1}(\alpha)$ therefore have degree $2$ and those in $T^{-1}(\beta)$ have degree $1$; see Figure \ref{fig:proof1}.

\newcommand{\matchingProofDiagram}[1]{%
  \resizebox{.7\linewidth}{!}{%
    \begin{tikzpicture}[matching slices]
      \coordinate (L) at (3.00,5.86);
      \coordinate (R) at (9.90,5.86);
      \coordinate (S) at (1.57,2.41);
      \coordinate (A4) at (2.08,3.55);
      \coordinate (A3) at (2.92,3.55);
      \coordinate (A2) at (4.29,3.55);
      \coordinate (A1) at (4.86,3.55);
      \coordinate (B2) at (6.98,7.48);
      \coordinate (B1) at (7.78,7.48);
      \coordinate (LowLeft) at (1.71,.94);
      \coordinate (UpperLeft) at (4.53,6.62);
      \coordinate (LowMiddle) at (4.11,2.30);
      \coordinate (UpperRight) at (7.21,8.87);
      \coordinate (LowRight) at (8.12,4.15);

      \def\matchingYPath{(S) -- (A4) ..
        controls (2.39,4.33) and (2.83,5.29) .. (L)}
      \def\matchingGammaPath{(S) ..
        controls (1.38,1.94) and (1.49,1.47) .. (LowLeft) ..
        controls (1.89,1.68) and (2.51,2.90) .. (A3) ..
        controls (3.45,4.45) and (4.18,5.61) .. (UpperLeft) ..
        controls (4.64,5.94) and (4.43,4.43) .. (A2) ..
        controls (4.21,3.16) and (4.16,2.72) .. (LowMiddle) ..
        controls (4.36,2.80) and (4.60,3.15) .. (A1) ..
        controls (5.59,4.87) and (6.57,6.12) .. (B2) ..
        controls (7.11,7.92) and (7.22,8.51) .. (UpperRight) ..
        controls (7.40,8.59) and (7.60,8.04) .. (B1) ..
        controls (8.00,6.59) and (8.16,5.61) .. (LowRight) -- (R)}

      \ifnum#1=1\relax
        \def\betaHeight{4.68}
        \path[name path=matching beta] (0,\betaHeight) -- (10,\betaHeight);
        \path[name path=matching Y] \matchingYPath;
        \path[name path=matching gamma] \matchingGammaPath;
        \path[name intersections={of=matching Y and matching beta,by=V5}];
        \path[name intersections={of=matching gamma and matching beta,
          sort by=matching gamma,by={U4,V3,U2,V1,U1}}];
        \coordinate (betaEnd) at (U1);
      \else
        \def\betaHeight{7.48}
        \coordinate (betaEnd) at (B1);
      \fi

      \draw[matching axis] (0,0) -- (0,9.65);
      \draw[matching axis] (0,0) -- (11.60,0);
      \node[matching axis label,left=3pt] at (0,9.55) {$t$};
      \node[matching axis label,anchor=north] at (11.66,-.11) {$x$};
      \foreach \lastPoint/\textlabel in {A1/\alpha,R/\tau(s_r),betaEnd/\beta} {
        \draw[matching guide] (0,0 |- \lastPoint) -- (\lastPoint);
        \node[matching axis label,left=3pt] at (0,0 |- \lastPoint) {$\textlabel$};
      }
      \foreach \pos/\textlabel in {3.00/Z(L),9.90/Z(0)} {
        \draw[matching guide] (\pos,0) -- (\pos,10.19);
        \draw[MatchingInk,line width=.75pt] (\pos,-.09) -- (\pos,.09);
        \node[matching axis label,below=3pt] at (\pos,0) {$\textlabel$};
      }
      \draw[matching dimension] (3.00,10.28) --
        node[matching axis label,above] {$r$} (9.90,10.28);

      \draw[matching branch,matching dashed] \matchingYPath;
      \draw[matching context,matching dashed] \matchingGammaPath;
      \begin{scope}
        \clip (0,3.55) rectangle (10,\betaHeight);
        \draw[matching curve] \matchingYPath;
        \draw[matching curve] \matchingGammaPath;
      \end{scope}
      \draw[matching alpha edge] (A4) -- (A3) (A2) -- (A1);
      \foreach \p in {L,R,S,A4,A3,A2,A1}
        \node[matching point] at (\p) {};
      \node[matching axis label] at (7.15,9.40) {$(T,Z)$};
      \node[matching axis label] at (1.48,3.10) {$Y$};
      \node[matching curve label] at (2.39,1.94) {$\gamma$};

      \ifnum#1=1\relax
        \draw[matching beta edge] (V5) -- (U4) (V3) -- (U2) (V1) -- (U1);
        \foreach \p in {V5,U4,V3,U2,V1,U1}
          \node[matching point] at (\p) {};
        \node[above left=5pt and 3pt] at (V5) {$v_5$};
        \node[above left=5pt and 2pt] at (U4) {$u_4$};
        \node[above right=5pt and 3pt] at (V3) {$v_3$};
        \node[above right=5pt and 10pt] at (U2) {$u_2$};
        \node[above left=5pt and 3pt] at (V1) {$v_1$};
        \node[above left=5pt and 1pt] at (U1) {$u_1$};
        \node[above left=4pt and 1pt] at (A4) {$u_5$};
        \node[below right=5pt and 2pt] at (A3) {$v_4$};
        \node[below left=5pt and 2pt] at (A2) {$u_3$};
        \node[below right=5pt and 2pt] at (A1) {$v_2$};
      \else
        \draw[matching beta edge] (B2) -- (B1);
        \foreach \p in {B2,B1}
          \node[matching point] at (\p) {};
        \node[above left=5pt and 0pt] at (A4) {$s_4(\alpha)$};
        \node[anchor=west,xshift=-1.5pt] at (3.08,3.18) {$s_3(\alpha)$};
        \node[above left=3pt and 2pt,xshift=1.5pt] at (A2) {$s_2(\alpha)$};
        \node[below right=4pt and 3pt] at (A1) {$s_1(\alpha)$};
        \node[above left=5pt and 3pt] at (B2) {$s_2(\beta)$};
        \node[above right=5pt and 3pt] at (B1) {$s_1(\beta)$};
      \fi
    \end{tikzpicture}%
  }%
}

\begin{figure}[htbp]
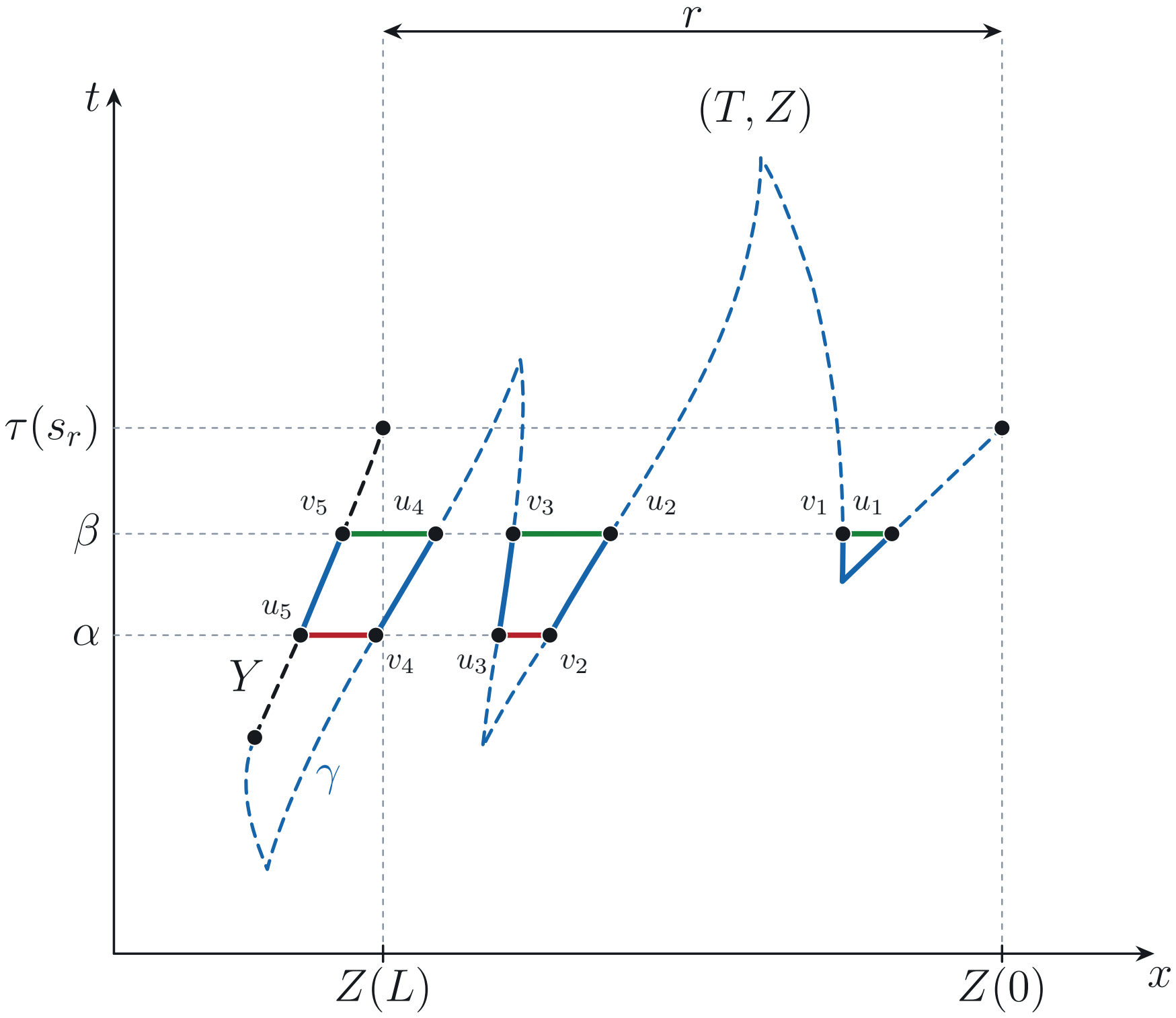

  \centering
  \matchingProofDiagram{1}
  \caption{The curve $(T,Z)$ follows $\gamma$ backwards and then follows $Y$.
    The red segments represent the edges of an optimal matching of the points
    at $T=\alpha$. The blue arcs and red segments induce the green pairing
    of the six points at $T=\beta$.}
  \label{fig:proof1}
\end{figure}

\vspace{0pt plus \baselineskip}

Each such component is a path with both endpoints in $T^{-1}(\beta)$. Up to renumbering we may assume that points in $\{s_{i}(\beta)\}_{i=1}^{2M(\beta)}=T^{-1}(\beta)$ are ordered in such a way that $s_{2k-1}(\beta)$ and $s_{2k}(\beta)$ belong to the same connected component in the graph $(V, E)$ for every $k\in \{1,\dots, M(\beta)\}$. Using the triangle inequality in each connected component intersecting $T^{-1}(\beta)$ and then summing over such components yields
\begin{align*}
    \sum_{k=1}^{M(\beta)}|Z(s_{2k-1}(\beta))-Z(s_{2k}(\beta))|&\le \sum_{\{s,s'\}\in E}|Z(s)-Z(s')|\\
    &\le \sum_{k=1}^{M(\alpha)}|Z(s_{2k-1}(\alpha))-Z(s_{2k}(\alpha))|+ \sum_{i=1}^{m}|Z(v_{i})-Z(u_{i})|\\
    &\le W_{r}(\alpha)+ \int_{T^{-1}([\alpha,\beta])}|Z'(s)| \dd s=W_{r}(\alpha)+\int_{\alpha}^{\beta}G(t) \dd t\,.
\end{align*}
In the last line we used \eqref{eq:choice-ordering-fiber-alpha-technical-lemma}, the bound $|Z(v_i)-Z(u_i)|\leq\int_{u_i}^{v_i}|Z'(s)| \dd s$, and the area formula. The left-hand side bounds $W_r(\beta)$ from above, which proves \eqref{eq:claim-ac-technical-lemma}.
Repeating the construction with the roles of $\alpha$ and $\beta$
interchanged gives 
\begin{equation}\label{eq:AC-estimate-technical-lemma}
    |W_{r}(\beta)-W_{r}(\alpha)|\le \int_{\alpha}^{\beta}G(s) \dd s\,.
\end{equation}
Since $G\in L^1(\R)$, this estimate extends $W_r$ uniquely from the dense set of regular levels to each component of $\R\setminus\{\tau(s_r)\}$. The same estimate holds by continuity on each component, so the extension is absolutely continuous and has finite one-sided limits at $\tau(s_r)$. We use this representative in $(iii)$.

A similar argument leads to the proof of formula \eqref{eq:onesided-limits-technical-lemma}. In this case we need to take regular levels $\alpha<\tau(s_{r})<\beta$. Then $T^{-1}([\alpha, \beta])$ is the disjoint union of closed intervals $\{[u_{i}, v_{i}]\}_{i=1}^{m}$ whose endpoints constitute exactly the set $\{u_{i}\}_{i=1}^{m}\cup \{v_{i}\}_{i=1}^{m}=\{0,L\}\cup T^{-1}(\alpha)\cup T^{-1}(\beta)$.  We choose orderings of $\{s_{i}(\alpha)\}_{i=1}^{2M(\alpha)}=T^{-1}(\alpha)$ and $\{s_{i}(\beta)\}_{i=1}^{2M(\beta)}=T^{-1}(\beta)$ corresponding to optimal matchings of $A_{r}(\alpha)$ and $A_{r}(\beta)$, respectively. Namely,
\begin{equation*}
    \sum_{k=1}^{M(\alpha)}|Z(s_{2k-1}(\alpha))-Z(s_{2k}(\alpha))|= W_{r}(\alpha)\,,\quad \sum_{k=1}^{M(\beta)}|Z(s_{2k-1}(\beta))-Z(s_{2k}(\beta))|= W_{r}(\beta)\,.
\end{equation*}
We then construct a graph $(V, E)$ with $V=\{0,L\}\cup T^{-1}(\alpha)\cup T^{-1}(\beta)$ and $E$ given by
\begin{equation*}
    E:= \left\{\{u_{i},v_{i}\}\right\}_{i=1}^{m}\cup \left\{\{s_{2k-1}(\alpha), s_{2k}(\alpha)\}\right\}_{k=1}^{M(\alpha)}\cup \left\{\{s_{2k-1}(\beta), s_{2k}(\beta)\}\right\}_{k=1}^{M(\beta)}\,;
\end{equation*}
see Figure \ref{fig:proof1} for edges $\{u_{i},v_{i}\}$ and  Figure \ref{fig:proof2} for the other edges.
\begin{figure}[htbp]
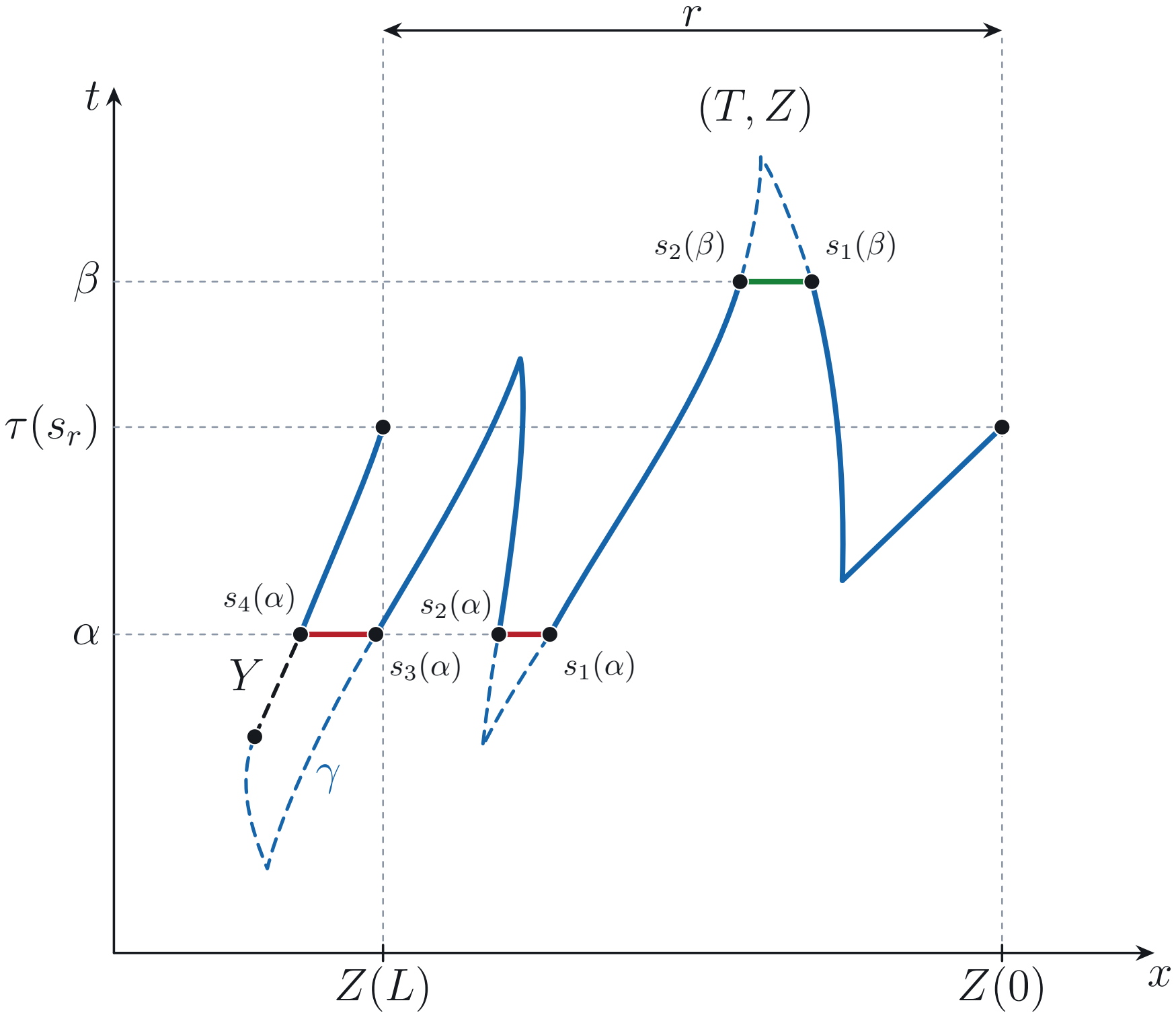

  \centering
  \matchingProofDiagram{2}
  \caption{The curve $(T,Z)$ follows $\gamma$ backwards and then follows $Y$. The blue arcs and the optimal matchings at $T=\alpha$ (red) and $T=\beta$ (green) form a path from $(T(0),Z(0))$ to $(T(L),Z(L))$.}\label{fig:proof2}
\end{figure}
As before, an interval edge that coincides with a matching edge forms an isolated component. Hence, in the component containing $0$, every vertex in $T^{-1}(\alpha)\cup T^{-1}(\beta)$ has two distinct incident edges, one of each type. Since $0$ has degree $1$, this component is a path and its other endpoint must be $L$.
Using the triangle inequality along this connected component we find
\begin{align*}
    r&=|Z(L)-Z(0)|\\
    &\le \sum_{\{s,s'\}\in E}|Z(s)-Z(s')|\\
    &\le \sum_{k=1}^{M(\alpha)}|Z(s_{2k-1}(\alpha))-Z(s_{2k}(\alpha))|+ \sum_{k=1}^{M(\beta)}|Z(s_{2k-1}(\beta))-Z(s_{2k}(\beta))|+\sum_{i=1}^{m}|Z(v_{i})-Z(u_{i})|\\
    &\le W_{r}(\alpha)+ W_{r}(\beta)+ \int_{T^{-1}([\alpha,\beta])}|Z'(s)| \dd s=W_{r}(\alpha)+W_{r}(\beta)+\int_{\alpha}^{\beta}G(t) \dd t\,.
\end{align*}
Since $G\in L^{1}$, the last term in the right-hand side vanishes as $\alpha\uparrow \tau(s_{r})$ and $\beta\downarrow \tau(s_{r})$. This gives \eqref{eq:onesided-limits-technical-lemma}. 

We finally prove \eqref{eq:derivative-optimal-matching}. Set $N(t):=\#T^{-1}(t)$. 
The area formula gives
$$
\int_0^1 \# T^{-1}(t) \dd t =\int_0^L |T'(s)| \dd s<\infty\,.
$$
Fix a regular level $t\neq \tau(s_r)$ which is also a Lebesgue point of $N$ and a differentiability point of $W_{r}$.
These conditions hold for a.e.~$t\in\R$.
Fix any optimal matching $\{(\bar x_k,\bar y_k)\}_{k=1}^{N_r(t)}$ of $A_r(t)$. For each pair choose $s_{2k-1}(t),s_{2k}(t)\in T^{-1}(t)$ with $Z(s_{2k-1}(t))=\bar x_k$ and $Z(s_{2k}(t))=\bar y_k$. Each spatial position now occurs an even number of times among the remaining preimages, which we pair at equal positions. This gives an ordering $T^{-1}(t)=\{s_i(t)\}_{i=1}^{2M(t)}$ such that
\begin{equation}\label{eq:choice-order-formula-derivative-technical-lemma}
    \sum_{k=1}^{M(t)}|Z(s_{2k-1}(t))-Z(s_{2k}(t))|= W_{r}(t)\,.
\end{equation}
Set $a_i:=T'(s_i(t))\ne0$. Choose pairwise disjoint closed intervals in $(0,L)$ containing the respective $s_i(t)$ in their interiors. Since $a_i\ne0$, every sufficiently nearby level has a preimage in each interval. Moreover, since $N$ is integer-valued and $t$ is a Lebesgue point of $N$,
\[
    \bigl|\{h\in(-\delta,\delta):N(t+h)\ne N(t)\}\bigr|
    \leq \int_{t-\delta}^{t+\delta}|N(u)-N(t)| \dd u
    =o(\delta) \qquad\text{as }\delta\downarrow0\,.
\]
Thus on each side of $t$ we can choose a sequence of regular levels $t+h_n\to t$ with $N(t+h_n)=2M(t)$. For either sequence and all sufficiently large $n$, there is exactly one preimage $s_i(t+h_n)$ in each interval. By compactness and continuity of $T$, we have $s_i(t+h_n)\to s_i(t)$. Hence differentiability and the trajectory identities imply
$$
s_i(t+h_n)=s_i(t)+ h_n/a_i +o(|h_n|)\,,
\qquad
Z(s_i(t+h_n))=Z(s_i(t))+h_n\,b(t,Z(s_i(t)))+o(|h_n|)\,.
$$
As a consequence, using \eqref{eq:choice-order-formula-derivative-technical-lemma} we find
\begin{align*}
    W_{r}(t+h_{n})&\le \sum_{k=1}^{M(t)}|Z(s_{2k-1}(t+h_{n}))-Z(s_{2k}(t+h_{n}))|\\
    &\leq \sum_{k=1}^{M(t)}|Z(s_{2k-1}(t))-Z(s_{2k}(t))|+|h_{n}|\sum_{k=1}^{M(t)}|b(t, Z(s_{2k-1}(t)))-b(t, Z(s_{2k}(t)))|+o(|h_{n}|)\\
    &=W_{r}(t)+|h_{n}|\sum_{k=1}^{M(t)}|b(t, Z(s_{2k-1}(t)))-b(t, Z(s_{2k}(t)))|+o(|h_{n}|)\,.
\end{align*}
Using sequences $h_{n}$ converging to zero from both sides along with the fact that $t$ is a differentiability point of $W_{r}$ we conclude \eqref{eq:derivative-optimal-matching}.
\end{proof}

\subsubsection*{A quantitative packing estimate.}

The derivative estimate in Lemma~\ref{lem:technical-derivative-matching} involves a sum of velocity differences over an optimal matching. In the following lemma, we bound this sum by grouping matched pairs according to their distance and using a packing argument to control the overlap of the balls enclosing pairs within each group. Here is where keeping the integral term in the Lusin--Lipschitz inequality from Lemma \ref{lemma:morrey} becomes relevant; see also Remark \ref{rmk:Lusin-Lipschitz}.  The following lemma is used in the proof of Theorem~\ref{thm:continuity-uniqueness} under the strict inequality
$$
\frac{1}{p}+\frac{1}{q}<1+\frac{1}{dq}\,.
$$
Its proof relies on an asymmetric Lusin--Lipschitz estimate following  the strategy from \cite{BCDL21}.
We give the proof of the endpoint case $\frac{1}{p}+\frac{1}{q}=1+\frac{1}{dq}$ separately in Lemma \ref{lemma:Lorentz-morrey} in  Section \ref{sec:critical} to highlight this difference. 
\begin{lemma} \label{lemma:packing}
Let $p \ge1$ and $v\in W^{1,p}(\T^{d};\R^{m})$. Fix a Lebesgue value representative of $v$. 
    Let $r>0$ and let $A=\{a_1,\dots,a_{2N}\}$ be a set  of points in $\overline{B_r(\bar z)}$, and let $\{(\bar x_i, \bar y_i)\}_{i=1}^N$ be an optimal matching of $A$.
\begin{itemize}

\smallskip
    \item [(i)] If $p>d$, 
    \begin{equation}\label{eq:packingmain}
 \sum_{i=1}^N |v(\bar x_i)-v(\bar y_i)|
 \le C_{d,p} r \left(\fint_{B_{3r}(\bar z)}| Dv |^p \dd x\right)^{1/p}
         N^{1-\frac{1}{p}}\,.
\end{equation}

\smallskip
\item [(ii)] If $p\in [1,d]$, fix $\alpha\in[0,p/d)$. We assume that the points of $A$ are Lebesgue points for $v$, and $M|Dv|(a)<\infty$ for any $a \in A$. Then,
\begin{equation}\label{eq:packingmain-pled}
 \sum_{i=1}^N |v(\bar x_i)-v(\bar y_i)|
 \le C_{d,p,\alpha}r\left(\fint_{B_{3r}(\bar{z})}| Dv |^{p} \dd x \right)^{\frac{\alpha}{p}}\left(\sum_{k=1}^{2N}M| Dv |(a_k)^{p\frac{1-\alpha}{p-\alpha}}\right)^{1-\frac{\alpha}{p}}\,.
\end{equation}
\end{itemize}
\end{lemma}

\begin{proof}
In case $(i)$, the representative chosen for $v$ is continuous, while in case $(ii)$, the assumptions on the points in $A$ ensure that $A\subset \T^d\setminus\mathcal N_v$, where $\mathcal N_v$ is
the exceptional set for Morrey's inequality \eqref{eq:Morrey-trick}.
Let $\delta_i:=|\bar x_i-\bar y_i|$. Pairs with $\delta_i=0$ contribute zero to the left-hand sides of both estimates. We group the positive-length edges into dyadic classes
$$
 \ell_j/2<\delta_i\le\ell_j\,,\qquad \ell_j=2r\,2^{-j}\,,\quad j\ge0\,.
$$
More precisely, we consider
$$K_j=\left\{i\in \{1,\dots,N\}: \delta_{i}\in (\ell_j/2, \ell_j] \right\}\,,$$
and we call $n_j = \# K_j$ the number of edges in the class $j$.

We claim that there is a dimensional constant $C_{d}>0$ such that the following bounded overlap property holds within each class $j$:
\begin{equation}\label{eq:claim-bounded-overlap}
    \sum_{i\in K_{j}} \mathbbm{1}_{B_{\ell_{j}}(\bar{x}_{i})}\le C_{d}\qquad \forall\, j\ge 0\,.
\end{equation}
For any $x \in \T^{d}$, we prove that $\# \{i\in K_{j}: \bar x_{i}\in B_{\ell_{j}/4} (x) \}\le C_{d}$. The claim above will then follow after a covering argument.
Let $n\in \N$ and $i_{1},\dots,i_{n}\in K_{j}$ be distinct indices such that $\bar{x}_{i_{k}}\in B_{\ell_{j}/4}(x)$ for all $k\in \{1,\dots,n\}$. We wish to prove that $n$ is bounded by a dimensional constant.
By the optimality of the matching, we have
\begin{equation*}
    |\bar{x}_{i_{k}} - \bar{y}_{i_{k}}|+ |\bar{x}_{i_{h}} - \bar{y}_{i_{h}}| \leq |\bar{x}_{i_{k}} - \bar{x}_{i_{h}}|+ |\bar{y}_{i_{k}} - \bar{y}_{i_{h}}|\qquad \forall\, k\ne h\in \{1,\dots,n\}
\end{equation*}
Then, since $| \bar{x}_{i_{k}} -\bar x_{i_{h}}|< \ell_{j}/2$,
$$|\bar{y}_{i_{k}} - \bar{y}_{i_{h}}| \geq \ell_j - |\bar{x}_{i_{k}} - \bar{x}_{i_{h}}|\geq \ell_j/2\qquad \forall\, k \ne h\in \{ 1, \dots, n\}\,.$$
Therefore the balls $\{B_{\ell_j/ 4 } (\bar{y}_{i_{k}})\}_{k=1}^{n}$ are pairwise disjoint. On the other hand, given that $|\bar{x}_{i_{k}}-x|\leq \ell_j/4$ and $|\bar{y}_{i_{k}} -\bar{x}_{i_{k}}| \leq \ell_j$, we deduce that $B_{\ell_j/ 4 } (\bar{y}_{i_k}) \subset B_{2\ell_j}(x)$ for any $k\in \{ 1, \dots, n\}$. Thus,
$$n c_{d} \ell_{j}^{d} \leq \left|\bigcup_{k=1}^n B_{\ell_j/ 4 } (\bar{y}_{i_k})\right| \leq |B_{2 \ell_j}(x)|\le C_{d}\ell_{j}^{d}\,.$$
Then $n$ is bounded by a dimensional constant, as desired. This proves claim \eqref{eq:claim-bounded-overlap}.

We now distinguish the two cases $p>d$ and $p\in [1,d]$, as in the statement.

\vspace{6pt plus \baselineskip minus 2pt}

\noindent \textit{Case $p>d$.}
For every $j\ge 0$, using Lemma \ref{lemma:morrey}, the definition of $K_{j}$ and \eqref{eq:claim-bounded-overlap}, we get
\begin{align*}
    \sum_{i\in K_j} |v(\bar{x}_i) - v(\bar{y}_i)|& \leq C_{d,p} \ell_j^{1 - \frac{d}{p}} \sum_{i\in K_j} \left (\int_{B_{\ell_j} (\bar{x}_i)} | Dv |^p \dd x \right)^{1/p}
    \\
    & \leq C_{d,p} \ell_j^{1 - \frac{d}{p}} n_j^{1- \frac{1}{p}} \left (\int_{\T^{d}}\sum_{i\in K_{j}}\mathbbm{1}_{B_{\ell_j} (\bar{x}_i)} |Dv|^p \dd x \right)^{1/p}\\
    &\le C_{d,p} \ell_j^{1 - \frac{d}{p}} n_j^{1- \frac{1}{p}}\left(\int_{B_{3r}(\bar z)}| Dv |^{p} \dd x \right)^{1/p}\,.
\end{align*}
Summing over $j$ and using $n_{j}\le N$, the geometric decay of $\ell_{j}$ and $p>d$ we obtain
\begin{equation*}
    \sum_{i=1}^N |v(\bar x_i)-v(\bar y_i)|\le C_{d,p}r^{1-\frac{d}{p}}\left(\int_{B_{3r}(\bar z)}| Dv |^{p} \dd x \right)^{1/p}N^{1-\frac{1}{p}}\le C_{d,p}r \left(\fint_{B_{3r}(\bar z)}| Dv |^p \dd x\right)^{1/p}
         N^{1-\frac{1}{p}}\,,
\end{equation*}
as desired.

\medskip

\noindent \textit{Case $p\in [1,d]$.} 
If $\alpha =0$, Lemma \ref{lemma:morrey} and $\delta_i \leq 2 r$ give directly \eqref{eq:packingmain-pled}. Hence, let $\alpha \in (0, p/d)$. In this case, arguing as above, Lemma \ref{lemma:morrey} gives
\begin{align*}
    &\sum_{i\in K_j} |v(\bar{x}_i) - v(\bar{y}_i)| \\
    &\qquad \leq C_{d,p,\alpha} \ell_j^{1 - \frac{d\alpha}{p}} \sum_{i\in K_j} \left (\int_{B_{\ell_j} (\bar{x}_i)} | Dv |^p \dd x \right)^{\frac{\alpha}{p}}\left(M| Dv |(\bar x_{i})^{1-\alpha}+M| Dv |(\bar y_{i})^{1-\alpha}\right)^{}
    \\
    &\qquad \leq C_{d,p,\alpha} \ell_j^{1 - \frac{d\alpha}{p}} \left (\int_{\T^{d}}\sum_{i\in K_{j}}\mathbbm{1}_{B_{\ell_j} (\bar{x}_i)} | Dv |^p \dd x \right)^{\frac{\alpha}{p}}\left(\sum_{i\in K_{j}}\left(M| Dv |(\bar x_{i})^{p\frac{1-\alpha}{p-\alpha}}+M| Dv |(\bar y_{i})^{p\frac{1-\alpha}{p-\alpha}}\right)\right)^{1-\frac{\alpha}{p}}\\
    &\qquad \le C_{d,p,\alpha} \ell_j^{1 - \frac{d\alpha}{p}} \left(\int_{B_{3r}(\bar z)}| Dv |^{p} \dd x \right)^{\frac{\alpha}{p}}
    \left(\sum_{i\in K_{j}}\left(M| Dv |(\bar x_{i})^{p\frac{1-\alpha}{p-\alpha}}+M| Dv |(\bar y_{i})^{p\frac{1-\alpha}{p-\alpha}}\right)\right)^{1-\frac{\alpha}{p}}\,.
\end{align*}
Summing over $j$, using H\"older inequality with exponent $p/\alpha$ and using the geometric decay of $\ell_{j}$ and $p/\alpha>d$ we obtain
\begin{align*}
    \sum_{i=1}^N |v(\bar x_i)-v(\bar y_i)|&\le C_{d,p,\alpha}\left(\int_{B_{3r}(\bar z)}| Dv |^{p} \dd x \right)^{\frac{\alpha}{p}}\left(\sum_{k=1}^{2N} M| Dv |(a_k)^{p\frac{1-\alpha}{p-\alpha}}\right)^{1-\frac{\alpha}{p}}\left(\sum_{j\ge 0}\ell_{j}^{\frac{p}{\alpha}-d}\right)^{\frac{\alpha}{p}}\\
    &\le C_{d,p,\alpha}r^{1-\frac{d\alpha}{p}}\left(\int_{B_{3r}(\bar z)}| Dv |^{p} \dd x \right)^{\frac{\alpha}{p}}\left(\sum_{k=1}^{2N}M| Dv |(a_k)^{p\frac{1-\alpha}{p-\alpha}}\right)^{1-\frac{\alpha}{p}} \,,
\end{align*}
as desired by  using $|B_{3r}(\bar z)|\le C_{d}r^d$. This concludes the proof.
\end{proof}

\subsection{Proof of the main results}
 In the proof of Theorem~\ref{thm:continuity-uniqueness}, a time reparametrization similar to \eqref{eq:parametrization} allows us to assume, without loss of generality, that $b\in L^\infty_tW^{1,p}_x$.
Let $b\in L^{\infty}([0,1]; W^{1,p}(\T^{d};\R^{d}))$ be a velocity field with $\diver b\in L^{\infty}([0,1]\times \T^{d})$, let $X$ be the associated extended regular Lagrangian flow and let $R\subseteq [0,1]\times \T^{d}$ be the full measure set of all points $\xi=(t_{0}, x_{0})$ for which
\begin{equation*}
    X(\cdot, \xi)\in AC([0,1]; \T^{d})\,,\quad X'(t, \xi)=b(t,X(t,\xi))\, \text{ for a.e.~} t\in (0,1)\,,\quad X(t_{0},\xi)=x_{0}\,.
\end{equation*}
 We use the spatial representatives of $b$ from Lemma \ref{lemma:morrey}, continuous for a.e.~$t\in(0,1)$ when $p>d$. Note that $R$ depends on the choice of a representative of $X$. We then consider the set of forward-backward trajectories of $b$ starting at points in $R$:
\begin{equation*}
    \Omega:=\left\{(\gamma,\xi): \gamma\in AC([0,1];[0,1]\times\T^d),\ \gamma\text{ solves }\eqref{eq:FB-ODE},\ \gamma(0)= \xi\in R\right\}\,.
\end{equation*}
To any $(\gamma, \xi)\in \Omega$ with $\gamma=(\tau, z)$ we associate the corresponding classical trajectory $X(\cdot, \xi)$ for which $z(0)=X(\tau(0), \xi)$. All the constructions introduced in Section \ref{sec:general-setting} apply to the two curves $\gamma$ and $X(\cdot, \xi)$: with a slight abuse of notation, in the following we will consider objects like $D$, $s_{r}$, $I_{r}$, $J_{r}$ associated to these two curves, keeping implicit the dependence on $(\gamma, \xi)$. The reader should think of $\Omega$ as the underlying space on which variables are defined as in probability theory, where the dependence on the element of the probability space is typically not explicitly mentioned. According to this convention, for any $r\ge 0$ we may define the set of curves in $\Omega$ which detach from the corresponding reparametrized regular Lagrangian flow curve by a distance greater than $r$:
\begin{equation*}
    \Omega_{r}:=\left\{(\gamma, \xi)\in \Omega: \sup_{s\in [0,1]}D(s)>r\right\}\,.
\end{equation*}
On the set $\Omega_{r}$, we may then consider the set $A_{r}(t)$, which, for almost every $t\in \R$ has finite and even cardinality $\# A_{r}(t)=2N_{r}(t)\in 2\N_0$, and the function $t\mapsto W_{r}(t)$, absolutely continuous away from $\tau(s_r)$, as given by Lemma \ref{lem:technical-derivative-matching}. With this notation in mind, we are now ready to prove our main results.

\begin{proof}[Proof of Theorem \ref{thm:ae-triviality-p>d}]
    It suffices to show that $\mathrm{e}_{0}(\Omega_{r})=\{\xi: \exists (\gamma, \xi)\in \Omega_{r}\}$ is negligible in $[0,1]\times \T^{d}$, for every $r>0$. We let $r_{j}\in (0,r)$ with $r_{j}\to 0^{+}$ and we consider the function $t\mapsto W_{r_{j}}(t)$ defined in $\Omega_{r}$. Thanks to Lemma \ref{lem:technical-derivative-matching}, we have
    \begin{align*}
        r_j &\le \lim_{t\downarrow\tau(s_{r_j})}W_{r_j}(t)
              +\lim_{t\uparrow\tau(s_{r_j})}W_{r_j}(t) \\
            &\le \int_{\tau(s_{r_j})}^{\infty}|W_{r_j}'(t)| \dd t
              +\int_{-\infty}^{\tau(s_{r_j})}|W_{r_j}'(t)| \dd t
             =\int_{J_{r_j}}|W_{r_j}'(t)| \dd t\,.
    \end{align*}
    Moreover, for a.e.~$t\in(0,1)$, the set $A_{r_{j}}(t)$ has finite even cardinality $\# A_{r_{j}}(t)=2N_{r_{j}}(t)\in 2\N_0$, $W_{r_{j}}$ is differentiable at $t$, and given $\{(\bar x_i, \bar y_i)\}_{i=1}^{N_{r_j}(t)}$ an optimal matching of $A_{r_{j}}(t)$, its derivative can be bounded as follows:
    \begin{equation*}
        |W_{r_{j}}'(t)|\le \sum_{i=1}^{N_{r_{j}}(t)}|b(t,\bar{x}_{i})-b(t,\bar{y}_{i})|\le C_{d,p} r_{j}\left(\fint_{B_{3r_{j}}(X(t, \xi))}| Db (t,x)|^p \dd x\right)^{1/p}
         N_{r_{j}}(t)^{1-\frac{1}{p}}\,,
    \end{equation*}
    where in the second inequality we used the fact that $A_{r_{j}}(t)\subset \overline{B_{r_{j}}(X(t,\xi))}$ and the packing estimate \eqref{eq:packingmain}. Integrating in time and using H\"older's inequality we deduce, in $\Omega_{r}$,
    \begin{equation}\label{eq:gronwall-p>d}
        1\le C_{d,p}\left(\int_{0}^{1}\fint_{B_{3r_{j}}(X(t,\xi))}| Db (t,x)|^{p} \dd x \dd t \right)^{1/p}\left(\int_{J_{r_{j}}}N_{r_{j}}(t) \dd t \right)^{1/p'}\,.
    \end{equation}
    We now make the following claims:
    \begin{gather}
        \liminf_{j\to \infty}\int_{0}^{1}\fint_{B_{3r_{j}}(X(t,\xi))}| Db (t,x)|^{p} \dd x \dd t <\infty\qquad \text{for a.e.~} \xi \in (0,1)\times \T^{d}\,. \label{eq:claim-1-proof-p>d}\\[3pt]
        \lim_{j\to \infty}\int_{J_{r_{j}}}N_{r_{j}}(t) \dd t =0\qquad \text{in $\Omega_{r}$}\,.\label{eq:claim-2-proof-p>d}
    \end{gather}
    \eqref{eq:claim-1-proof-p>d} and \eqref{eq:claim-2-proof-p>d} together imply that \eqref{eq:gronwall-p>d} fails for almost every $\xi\in \mathrm{e}_{0}(\Omega_{r})$, from which we conclude $| \mathrm{e}_{0}(\Omega_{r})|=0$, as desired.

    To prove \eqref{eq:claim-1-proof-p>d} note that Fubini's theorem and the bounded compression of the regular Lagrangian flow give
\begin{equation*}
\begin{aligned}
    &\int_{0}^{1}\int_{\T^{d}}\int_{0}^{1}\fint_{B_{3r_{j}}(X(t,t_{0},x_{0}))}| Db (t,x)|^{p} \dd x \dd t \dd x_{0} \dd t_{0}\\
    &\qquad \le \int_{0}^{1}\int_{0}^{1}\int_{\T^{d}}| Db (t,x)|^{p}\frac{|\{x_{0}\in \T^{d}: X(t,t_{0},x_{0})\in B_{3r_{j}}(x)\}|}{|B_{3r_{j}}|} \dd x \dd t \dd t_{0}\\
    &\qquad  \le C_{X} \lVert Db \rVert_{L^{\infty}_{t}L^{p}_{x}}^{p}<\infty\,.
\end{aligned}
\end{equation*}
Then, by Fatou's lemma,
\begin{equation*}
    \int_{0}^{1}\int_{\T^{d}}\liminf_{j\to \infty}\int_{0}^{1}\fint_{B_{3r_{j}}(X(t,\xi))}| Db (t,x)|^{p} \dd x \dd t \dd x_{0} \dd t_{0}<\infty\,,
\end{equation*}
which implies \eqref{eq:claim-1-proof-p>d}. Now, for $(\gamma, \xi)\in \Omega_{r}$ with $\gamma=(\tau, z)$, we call $N(t):= \# \tau^{-1}(t)$ the total multiplicity of the time slice $t$, and we note that by the area formula,
\begin{equation*}
    \int_{0}^{1} N(t) \dd t = \int_{0}^{1}|\tau'(s)| \dd s < \infty\,,
\end{equation*}
where we used absolute integrability of $\tau$. Since by the construction $2N_{r_{j}}(t)\le N(t)+1$, and $|J_{r_j }|\le \int_{s_0}^{s_{r_j}} | \tau'( s) | \dd s \to 0$, the dominated convergence theorem gives $\mathbbm{1}_{J_{r_{j}}}N_{r_{j}}\to 0$ in $L^{1}([0,1])$. This shows \eqref{eq:claim-2-proof-p>d}. The proof is thus concluded.
\end{proof}

\begin{proof}[Proof of Theorem \ref{thm:continuity-uniqueness}]
By the argument outlined in Remark \ref{rmk:reparametrization-zero-endpoints}, we may reduce to studying the case $\rho_{0}\equiv \rho_{1}\equiv 0$, and it suffices to show that $\rho\equiv0$. Let $\eta$ be a measure concentrated on $\Sigma_{b}$ as in Lemma \ref{lem:superposition-signed}. By Lemma \ref{lemma:main}, it suffices to show that for $\eta$-a.e.~$(\gamma, \xi)\in \Sigma_{b}$, the forward-backward curve $\gamma$ is trivial.

In the case $p>d$, we already proved in Theorem \ref{thm:ae-triviality-p>d} that almost every starting point $\xi \in (0,1)\times \T^{d}$ admits only trivial forward-backward curves. Since $(\mathrm{e}_{0})_{\#}\eta = |\rho| \dd t \dd x$ is absolutely continuous, $\eta$-a.e.~triviality follows in this case. From now on we will assume that $1<p< d$ and thus $q>1$. With the notations and conventions introduced at the beginning of this section, we will show that for every $r>0$,
\begin{equation*}
    \eta(\Omega_{r})=0\,.
\end{equation*}

The condition $\frac{1}{p}+\frac{d-1}{dq}\le 1$ implies that there is some $\alpha\in ( 0,p/d]$ such that, taking $u:=p\frac{1-\alpha}{p-\alpha}$, 
\begin{equation*}
    uq'\le p\,.
\end{equation*}
Fix one such $\alpha$. Also, consider the function $g(t,x):= M| Db_{t}|(x)$. The argument is very similar to the one used in the proof of Theorem \ref{thm:ae-triviality-p>d}. Fix a sequence $r_{j}\in (0,r)$ with $r_{j}\to 0$, and use Lemma \ref{lem:technical-derivative-matching} and the packing estimate \eqref{eq:packingmain-pled}, or \eqref{eq:packingmain-pled-equality} in the case $\alpha=p/d$, to deduce that\footnote{To be precise, we should first set $\mathcal N$ to be a Borel space-time null set containing the points $(t,x)$ where $x$ is not a Lebesgue point of $b_t$ or $g(t,x)=\infty$, as well as all the exceptional time slices. The superposition property \eqref{eq:signed-superposition-mass-condition} and Fubini theorem give $|E_\gamma|=0$ for $\eta$-a.e.~$(\gamma, \xi)$, where $ E_\gamma:=\{s:\gamma(s)\in\mathcal N\}$.
Thus,  $\tau(E_\gamma)$ is null, and for a.e.~$t$,  every point of $A_r(t)$ satisfies the assumption in Lemma \ref{lemma:packing}.} for $\eta$-a.e.~$(\gamma,\xi)\in \Omega_r$
\begin{equation}\label{eq:intermediate-gronwall-proof-pled}
    1\le C_{d,p,\alpha}\int_{ J_{r_{j}}}\left(\fint_{B_{3r_{j}}(X(t,\xi))}| Db(t,x) |^{p} \dd x \right)^{\frac{\alpha}{p}}\left(\sum_{x\in A_{r_{j}}(t)}g(t,x)^{u}\right)^{1-\frac{\alpha}{p}} \dd t\,.
\end{equation}
By the definition of $A_{r_{j}}(t)$, for a.e.~$t\in \R$ we have
\begin{equation*}
    \sum_{x\in A_{r_{j}}(t)}g(t,x)^{u}\le \mathbbm{1}_{I_{r_j} }(t)g(t, X(t,\xi))^{u}+\sum_{s\in [s_{0},s_{r_{j}}]:\tau(s)=t}g(t,z(s))^{u}\,.
\end{equation*}
Moreover, recalling that $\tau'\in\{\pm1\}$ almost everywhere for $\eta$-a.e.~$(\gamma, \xi) \in \Omega_r$, the area formula gives
\begin{equation*}
    \int_{ J_{r_{j}}}\sum_{s\in [s_{0},s_{r_{j}}]:\tau(s)=t}g(t,z(s))^{u} \dd t= \int_{s_{0}}^{s_{r_j} }g(\gamma(s))^{u} \dd s\,.
\end{equation*}
Therefore, applying H\"older's inequality to the right-hand side of \eqref{eq:intermediate-gronwall-proof-pled} we obtain
\begin{equation}\label{eq:gronwall-proof-pled}
    1\le C_{d,p,\alpha}\left(\int_{0}^{1}\fint_{B_{3r_{j}}(X(t,\xi))}| Db (t,x)|^{p} \dd x \dd t \right)^{\frac{\alpha}{p}}\left(\int_{I_{r_{j}}}g(t,X(t,\xi))^{u} \dd t + \int_{s_{0}}^{s_{r_{j}}}g(\gamma(s))^{u} \dd s\right)^{1-\frac{\alpha}{p}}\,.
\end{equation}
Now, in the proof of Theorem \ref{thm:ae-triviality-p>d} we showed \eqref{eq:claim-1-proof-p>d}, from which, using that $(\mathrm{e}_{0})_{\#}\eta= |\rho| \dd t \dd x$ is absolutely continuous, we deduce
\begin{equation}\label{eq:claim-1-proof-pled}
    \liminf_{j\to \infty}\int_{0}^{1}\fint_{B_{3r_{j}}(X(t,\xi))}| Db (t,x)|^{p} \dd x \dd t <\infty\qquad \text{for $\eta$-a.e.~$(\gamma, \xi) \in \Omega_{r}$}\,.
\end{equation}
We now claim that
\begin{equation}\label{eq:claim-2-proof-pled}
    \lim_{j\to \infty}\left(\int_{I_{r_{j}}}g(t,X(t,\xi))^{u} \dd t + \int_{s_{0}}^{s_{r_{j}}}g(\gamma(s))^{u} \dd s\right)= 0\qquad \text{for $\eta$-a.e.~$(\gamma, \xi) \in \Omega_{r}$}\,.
\end{equation}
\eqref{eq:claim-1-proof-pled} and \eqref{eq:claim-2-proof-pled} together invalidate \eqref{eq:gronwall-proof-pled} for $\eta$-a.e.~$(\gamma, \xi)\in \Omega_{r}$, giving $\eta(\Omega_{r})=0$, as desired.

On the one hand the maximal estimate gives
\begin{equation*}
    \int_{0}^{1}\int_{\T^{d}}g(t,x)^{ p } \dd x \dd t \le C_{d,p} \int_{0}^{1}\int_{\T^{d}}| Db (t,x)|^{ p } \dd x \dd t <\infty\,.
\end{equation*}
On the other hand, H\"older's inequality and $uq'\le p$, yields
\begin{equation*}
    \int_{0}^{1}\int_{\T^{d}}g(t,x)^{u}|\rho(t,x)| \dd x \dd t \le \left(\int_{0}^{1}\int_{\T^{d}}g(t,x)^{uq'} \dd x \dd t \right)^{1/q'}\left(\int_{0}^{1}\int_{\T^{d}}|\rho(t,x)|^{q} \dd x \dd t \right)^{1/q}<\infty\,.
\end{equation*}
As a consequence, firstly, using the bounded compression of the regular Lagrangian flow we find
\begin{equation*}
    \int_{0}^{1}\int_{\T^{d}}\int_{0}^{1}g(t,X(t,t_{0},x_{0}))^{u} \dd t \dd x_{0} \dd t_{0}\le C_{X} \int_{0}^{1}\int_{\T^{d}}g(t,x)^{u} \dd x \dd t <\infty\,.
\end{equation*}
Therefore, $|I_{r_j }| \le |s_{r_j }-s_0 | \to0$ and the dominated convergence theorem give
\begin{equation*}
    \lim_{j\to \infty}\int_{I_{r_{j}}}g(t,X(t,\xi))^{u} \dd t= 0\qquad \text{for a.e.~$\xi \in (0,1)\times \T^{d}$}\,.
\end{equation*}
Hence, from $(\mathrm{e}_{0})_{\#}\eta=|\rho| \dd t \dd x \ll \mathscr{L}^{d+1}$,
\begin{equation*}
    \lim_{j\to \infty}\int_{I_{r_{j}}}g(t,X(t,\xi))^{u} \dd t= 0\qquad \text{for $\eta$-a.e.~$(\gamma,\xi) \in \Omega_{r}$}\,.
\end{equation*}
Secondly, since $(\mathrm{e}_{s})_{\#}\eta=|\rho| \dd t \dd x$ for every $s\in [0,1]$,
\begin{equation*}
    \int_{\Sigma_{b}}\int_{0}^{1}g(\gamma(s))^{u} \dd s \dd \eta(\gamma, \xi) = \int_{0}^{1}\int_{\T^{d}}g(t,x)^{u}|\rho(t,x)| \dd x \dd t <\infty\,.
\end{equation*}
Therefore, because of $s_{r_{j}}\to s_{0}$, the dominated convergence theorem yields
\begin{equation*}
    \lim_{j\to \infty}\int_{s_{0}}^{s_{r_{j}}}g(\gamma(s))^{u} \dd s= 0\qquad \text{for $\eta$-a.e.~$(\gamma, \xi)\in \Omega_{r}$}\,.
\end{equation*}
We have thus obtained \eqref{eq:claim-2-proof-pled}, concluding the proof.
\end{proof}

\section{The endpoint cases} \label{sec:critical}
In this final section, we study the uniqueness of Theorem \ref{thm:continuity-uniqueness} at the endpoint of the optimal range \eqref{eq:optimal-threshold}, i.e.~for integrability exponents $p,q$ such that   
$$ \frac{1}{p}+ \frac{1}{q} = 1 + \frac{1}{d q}\,.$$
The case $(p,q)=(d,1)$ needs a special treatment: we will prove that almost everywhere triviality of forward-backward curves, and consequently uniqueness of $L^{1}$ solutions of the continuity equation, holds in the case of Sobolev velocity fields with gradient in the Lorentz space $L^{d,1}(\T^{d})$; see \cite{BCDL21} for the same analysis carried out in the case of non-negative solutions. We recall the definition of the Lorentz space: 
\begin{equation*}
    L^{d,1}(\T^{d}):=\left\{f\in L^{1}(\T^{d}): \lVert f\rVert_{L^{d,1}}<\infty\right\}\,,\qquad \text{where }\quad \lVert f\rVert_{L^{d,1}}:= \int_{0}^{\infty}|\{|f|>\lambda\}|^{1/d}\dd \lambda\,,
\end{equation*}
and that a classical result of Stein \cite{S81} states that functions with gradient in $L^{d,1}$ have a continuous representative.
We now prove a finer version of Lemma \ref{lemma:packing} which adapts precisely to the critical case considered in this section. 
The proof uses Morrey's inequality  \eqref{eq:Morrey-trick} directly within the packing argument of Lemma \ref{lemma:packing}, and afterwards proceeds by the asymmetric splitting used in the proof of Lemma \ref{lemma:morrey}.
\begin{lemma}\label{lemma:Lorentz-morrey}
Let $p \ge1$ and $v\in W^{1,p}(\T^{d};\R^{m})$. Fix a Lebesgue value representative of $v$.
    Let $r>0$ and let $A=\{a_1,\dots,a_{2N}\}$ be an indexed family of points in $\overline{B_r(\bar z)}$, and let $\{(\bar x_i, \bar y_i)\}_{i=1}^N$ be an optimal matching of $A$.
\begin{itemize}

\smallskip
    \item [(i)] If $p=d$, and $Dv\in L^{d,1}(\T^{d}; \R^{m\times d})$, then
     \begin{equation}\label{eq:Lorentz-packingmain}
 \sum_{i=1}^N |v(\bar x_i)-v(\bar y_i)|
 \le C_{d}\left\lVert \mathbbm{1}_{B_{3r}(\bar z)} Dv\right\rVert_{L^{d,1}} N^{1-\frac{1}{d}}\,.
\end{equation}

\smallskip
\item [(ii)] If $p\in [1,d)$, assume that the points  of $A$ are Lebesgue points for $v$ and $M|Dv|(a)<\infty$ for any $a \in A$. Then,
\begin{equation}\label{eq:packingmain-pled-equality}
 \sum_{i=1}^N |v(\bar x_i)-v(\bar y_i)|
 \le C_{d,p}r\left(\fint_{B_{3r}(\bar{z})}| Dv |^{p} \dd x \right)^{\frac{1}{d}}\left(\sum_{k=1}^{2N}M| Dv |(a_k)^{\frac{d-p}{d-1}}\right)^{1-\frac{1}{d}}\,.
\end{equation}
\end{itemize}
\end{lemma}
\begin{proof}
In case $(i)$, the representative chosen for $v$ is continuous, while in case $(ii)$, the assumptions on the points in $A$ ensure that $A\subset \T^d\setminus\mathcal N_v$, where $\mathcal N_v$ is
the exceptional set for Morrey's inequality \eqref{eq:Morrey-trick}. 
We call $\dist_{A}:\T^{d}\to [0,\infty)$ the distance function from the set $A$. We claim that there is a dimensional constant $C_{d}$ such that 
\begin{equation}\label{eq:claim-packing-critical}
     \sum_{i=1}^N |v(\bar x_i)-v(\bar y_i)|\le C_{d}\int_{B_{3r}(\bar z)}\dist_{A}(z)^{1-d}|D v(z)|\dd z\,.
\end{equation}
To prove this, for every $a\in A$, call $\delta_{a}$ the length of the edge of the optimal matching containing $a$. Applying \eqref{eq:Morrey-trick} for every edge and summing over the edges, we obtain
\begin{equation}\label{eq:first-bound-proof-claim-packing-sharp}
    \begin{aligned}
    \sum_{i=1}^N |v(\bar x_i)-v(\bar y_i)|&\le C_{d} \sum_{i=1}^{N}\int_{B_{|\bar x_{i}-\bar y_{i}|}(\bar x_{i})\cap B_{|\bar x_{i}-\bar y_{i}|}(\bar y_{i})}\left(\frac{1}{|z-\bar x_{i}|^{d-1}}+\frac{1}{|z-\bar y_{i}|^{d-1}}\right)|Dv(z)|\dd z\\
    &\le C_{d} \sum_{a\in A}\int_{B_{\delta_{a}}(a)}\frac{|D v(z)|}{|z-a|^{d-1}}\dd z\,.
\end{aligned}
\end{equation}
Now, using the optimality of the matching similarly to the proof of Lemma \ref{lemma:packing}, for every $z\in \T^{d}$, and every $h>0$, one gets the following intersection property:
\begin{equation*}
    \# \{a\in A\cap B_{2h}(z): \delta_{a}\ge h\}\le C_{d}\,.
\end{equation*}
As a consequence, for $z\notin A$, splitting $A$ into the disjoint sets $A_{k}(z):=\{a\in A:2^{k}\dist_{A}(z)\le |z-a|<2^{k+1}\dist_{A}(z)\}$, we get 
\begin{align*}
    \sum_{a\in A}\mathbbm{1}_{B_{\delta_{a}}(a)}(z)|z-a|^{1-d}&= \sum_{k=0}^{\infty}\sum_{a\in A_{k}(z)}\mathbbm{1}_{B_{\delta_{a}}(a)}(z)|z-a|^{1-d}\\
    &\le \sum_{k=0}^{\infty}(2^{k}\dist_{A}(z))^{1-d}\#\{a\in A_{k}(z): \delta_{a}\ge 2^{k}\dist_{A}(z)\}\le C_{d}\dist_{A}(z)^{1-d}\,.
\end{align*}
This, combined with \eqref{eq:first-bound-proof-claim-packing-sharp} gives precisely \eqref{eq:claim-packing-critical}.
\smallskip

We distinguish the two cases as in the statement.

\smallskip

\noindent \textit{Case $p=d$.} Assume that $Dv \in L^{d,1}(\T^{d}; \R^{m\times d})$.
We observe that for every $\lambda>0$, the union bound gives
$$
    \bigl|\{z:\dist_A(z)^{1-d}>\lambda\}\bigr|
    \le \sum_{a\in A}\bigl|B_{\lambda^{-1/(d-1)}}(a)\bigr|
    \le C_{d} N \lambda^{-d'}\,,
    \qquad d'=\frac{d}{d-1}\,.
$$
Thus, by H\"{o}lder regularity in Lorentz spaces\footnote{We are using $\lVert fg\rVert_{L^{1}}\le C_{d}\lVert f\rVert_{L^{d',\infty}}\lVert g\rVert_{L^{d,1}}$, where $\lVert f\rVert_{L^{d',\infty}}:= \sup_{\lambda>0}\lambda|\{|f|>\lambda\}|^{1/d'}$.},
\begin{align*}
    \int_{B_{3r}(\bar z)}
        \dist_A(z)^{1-d}|Dv(z)|\,\dd z
    &\le C_{d}\|\dist_A^{1-d}\|_{L^{d',\infty}}
        \|\mathbbm{1}_{B_{3r}(\bar z)}Dv\|_{L^{d,1}}\\
    &\le C_{d} N^{1-1/d}
        \|\mathbbm{1}_{B_{3r}(\bar z)}Dv\|_{L^{d,1}}\,.
\end{align*}
By \eqref{eq:claim-packing-critical} we obtain point $(i)$. 

\smallskip

\noindent \textit{Case $p\in [1,d)$.}
For any $a\in A$ we call $V_a$ the set of points $z$ for which $a$ is a nearest endpoint, i.e.~$V_{a}:=\{z\in \T^{d}: \dist_{A}(z)=|z-a|\}$.
For every $a\in A$, the same interpolation argument used in the proof of point $(ii)$ in Lemma \ref{lemma:morrey} with $\alpha=p/d$ gives
\begin{equation*}
    \int_{V_{a}\cap B_{3r}(\bar z)}\frac{|Dv(z)|}{|z-a|^{d-1}} \dd z\le C_{d,p}\left(\int_{V_{a}\cap B_{3r}(\bar z)}|Dv|^{p} \dd z\right)^{1/d}M|Dv|(a)^{1-p/d}\,. 
    \end{equation*}
Summing over $a\in A$ and using H\"{o}lder inequality with exponents $d, d'$ we get
\begin{align*}
    \int_{B_{3r}(\bar z)}\dist_{A}(z)^{1-d}|D v(z)|\dd z&\le \sum_{a\in A}\int_{V_{a}\cap B_{3r}(\bar z)}\frac{|Dv(z)|}{|z-a|^{d-1}} \dd z\\
    &\le C_{d,p}\left(\int_{B_{3r}(\bar{z})}| Dv |^{p} \dd z \right)^{\frac{1}{d}}\left(\sum_{a\in A}M| Dv |(a)^{\frac{d-p}{d-1}}\right)^{1-\frac{1}{d}}\,.
\end{align*}
By \eqref{eq:claim-packing-critical} we obtain point $(ii)$.
\end{proof}
\begin{theorem} \label{thm:ae-triviality-Lorentz}
    For $d\ge 2$, let  $b\in L^{\infty}([0,1]; W^{1,1}(\T^{d};\R^{d}))$ be a velocity field such that $D b \in L^{\infty}([0,1]; L^{d,1}(\T^{d}; \R^{d\times d}))$ and $\diver b\in L^{\infty}([0,1]\times \T^{d})$, and let $X$ be the regular Lagrangian flow of $b$. We use a Borel representative of $b$ such that $b(t,\cdot)$ is continuous for a.e.~$t\in(0,1)$. Then, for a.e.~$\xi \in (0,1)\times \T^{d}$, the following holds: if $\gamma=(\tau,z):[0,1]\to [0,1]\times \T^{d}$ is an absolutely continuous curve that solves \eqref{eq:FB-ODE} with $\gamma(0)=\xi$, then
    \begin{equation*}
        z(s) = X(\tau(s), \tau(0), z(0))\qquad \forall\, s\in [0,1]\,.
    \end{equation*}
\end{theorem}
\begin{proof}
    The argument is exactly the same as in the proof of Theorem \ref{thm:ae-triviality-p>d}, but using the improved packing estimate \eqref{eq:Lorentz-packingmain} for the Lorentz scale, instead of \eqref{eq:packingmain}. Therefore, we will limit ourselves to sketching the few modifications needed to adapt that proof in this case. 

    We fix $r>0$ and a sequence $r_{j}\in (0,r)$ with $r_{j}\to 0^{+}$. In the set $\Omega_{r}$, by the same steps that brought to inequality \eqref{eq:gronwall-p>d}, using this time \eqref{eq:Lorentz-packingmain} in place of \eqref{eq:packingmain} we derive
    \begin{equation*}
        1\le C_{d}\left(\int_{0}^{1}r_{j}^{-d}\left\lVert \mathbbm{1}_{B_{3r_{j}}(X(t,\xi))}Db(t,\cdot)\right\rVert_{L^{d,1}}^{d} \dd t \right)^{1/d}\left(\int_{J_{r_{j}}}N_{r_{j}}(t) \dd t \right)^{1/d'}\,.
    \end{equation*}
    As in the proof of Theorem \ref{thm:ae-triviality-p>d}, to conclude we just need to show that the first factor in the right-hand side above is uniformly bounded along a subsequence as $j\to \infty$ for almost every $\xi \in [0,1]\times \T^{d}$. 
    For any $t_{0}, t \in [0,1] $, using the Minkowski inequality, Fubini and bounded compression of the regular Lagrangian flow, we deduce that 
    \begin{align*}
        &\left(\int_{\T^{d}}\left\lVert \mathbbm{1}_{B_{3r_{j}}(X(t,t_{0}, x_{0}))}Db(t,\cdot)\right\rVert_{L^{d,1}}^{d}\dd x_{0}\right)^{1/d}\\
        &\qquad \qquad \le \int_{0}^{\infty}\left(\int_{\T^{d}}\left|\{|D b(t,\cdot)|>\lambda\}\cap B_{3r_{j}}(X(t,t_{0},x_{0}))\right|\dd x_{0}\right)^{1/d}\dd \lambda\\
        & \qquad \qquad = \int_{0}^{\infty}\left(\int_{\{| D b(t,\cdot)|>\lambda\}}\left|\{x_{0}\in \T^{d}: X(t,t_{0},x_{0})\in B_{3r_{j}}(x)\}\right|\dd x \right)^{1/d}\dd \lambda\\
        & \qquad \qquad  \le \left(C_{X}|B_{3r_{j}}|\right)^{1/d}\lVert D b(t,\cdot)\rVert_{L^{d,1}}\,.
    \end{align*}
    Thus, Fatou's lemma concludes the proof as before.
\end{proof}

\begin{remark}
It also holds true the stronger statement: for every $t_{0}\in [0,1]$, for almost every $x_{0}\in \T^{d}$, every forward-backward curve $\gamma=(\tau,z)$ starting at $(t_{0},x_{0})$ is trivial, and $z\equiv X(\tau, t_{0},x_{0})$. Indeed, fix some $t_{0}\in [0,1]$. By Theorem \ref{thm:ae-triviality-Lorentz} and Fubini, there is some $t_{1}\in (0,1)$ such that forward-backward trajectories starting at $(t_{1},x_{1})$ are reparametrizations of $X(\cdot, t_{1},x_{1})$ for every $x_{1}\in \T^{d}\setminus \mathcal N$ with $|\mathcal N|=0$. Let now $\gamma=(\tau,z)$ be a forward-backward curve starting at $(t_{0},x_{0})$, where $x_{0}=X(t_{0},t_{1},x_{1})$ for some $x_{1}\in \T^{d}\setminus \mathcal N$. Then, $z\equiv X(\cdot, t_{0}, x_{0})$, otherwise, concatenating $X(\cdot, t_{1},x_{1})$ and $\gamma$ at the point $(t_{0},x_{0})$ would produce a nontrivial forward-backward curve starting at $(t_{1},x_{1})$. By the bounded compression of $X$, the set of such $x_{0}$ has full measure in $\T^{d}$. This concludes the argument. \fr
\end{remark}

The following result is a direct consequence of Theorem \ref{thm:ae-triviality-Lorentz} and Lemma \ref{lemma:main}; see the exact same argument carried out in the proof of Theorem \ref{thm:continuity-uniqueness}, case $p>d$.
\begin{theorem}\label{thm:uniqueness-Lorentz}
    For $d\ge 2$, let $b\in L^{1}([0,1]; W^{1,1}(\T^{d};\R^{d}))$ be a velocity field such that $D b \in L^{1}([0,1]; L^{d,1}(\T^{d}; \R^{m\times n}))$ and $\diver b\in L^{\infty}([0,1]\times \T^{d})$. Then, for every $\rho_{0} \in L^{1}(\T^{d})$, the continuity equation \eqref{eq:continuity} admits a unique weak solution 
$
 \rho\in L^\infty\left([0,1];L^1(\mathbb T^d)\right)
$
 with $\rho(0,\cdot)=\rho_{0}$.
This weak solution is Lagrangian, i.e.
\begin{equation*}
    \rho(t,\cdot)\mathscr{L}^{d}= X(t,0,\cdot)_{\#}(\rho_{0}\mathscr{L}^{d})\qquad \forall\, t\in[0,1]\,,
\end{equation*}
where $X$ denotes the unique regular Lagrangian flow of $b$.
\end{theorem}

\section*{Acknowledgements}

The authors would like to thank Maria Colombo, their Ph.D. advisor, for introducing them to this problem and for her enthusiasm, which further stimulated their curiosity in the last three years. They would also like to thank Camillo De Lellis for encouraging the investigation of the critical cases of Section \ref{sec:critical}.
RC acknowledges the support of the Swiss State Secretariat for Education, Research and Innovation (SERI) under contract number MB22.00034 through the project TENSE, and by the Swiss National Science Foundation (SNF grant PZ00P2\_208930). MS acknowledges the support of the SNF grant FLUTURA: Fluids, Turbulence, Advection No. 212573.

\section*{Declaration of use of AI}
We used ChatGPT 5.5 Pro and ChatGPT 5.6 Sol during the development and preparation of this paper, and ChatGPT 6.1 Sol during its final stages. 
The project began three years ago. We initially expected non-uniqueness of solutions in the range \eqref{eq:open}, because the integral in \eqref{eq:not-integrable} is in general unbounded. We first asked ChatGPT 5.5 Pro to explore their proposed strategies for proving non-uniqueness, but none of these attempts succeeded. This led us to question the strength of the heuristic arguments based on \eqref{eq:not-integrable} supporting their expectation of non-uniqueness. We then began working with ChatGPT 5.6 Sol on the uniqueness of forward–backward trajectories. After several attempts and exchanges, ChatGPT 5.6 Sol produced a proof in the non-optimal regime $p > d+1$. It presented the proof in a 55-page manuscript that was difficult to follow.
However, within that manuscript, we found a beautiful idea: the introduction of an optimal matching cost similar to \eqref{eq:distance}, with an additional constraint involving the signs assigned to the points, positive for forward motion and negative for backward motion. We recognized the potential of this idea to establish uniqueness in the full range and developed the strategy further.
All AI-generated suggestions, computations, and references were independently verified. 
The resulting document is entirely
human written.

\bibliography{Refs_Signed_solutions.bib}
\bibliographystyle{abbrv}

\end{document}